\documentclass[11pt]{article}
\usepackage[margin=1in]{geometry}
\usepackage[T1]{fontenc}
\usepackage{lmodern}
\usepackage{amsmath,amssymb,amsthm,mathtools,mathrsfs,booktabs,microtype,enumitem,xcolor}
\usepackage[colorlinks=true,linkcolor=blue,citecolor=blue,urlcolor=blue]{hyperref}
\newtheorem{theorem}{Theorem}[section]
\newtheorem{lemma}[theorem]{Lemma}
\newtheorem{proposition}[theorem]{Proposition}
\newtheorem{corollary}[theorem]{Corollary}

\theoremstyle{remark}
\newtheorem{remark}[theorem]{Remark}

\newcommand{\Zp}{\mathbb Z_p}
\newcommand{\Fp}{\mathbb F_p}
\newcommand{\F}[2]{{}_{#1}F_{#2}}

\newcommand{\dd}{\,\mathrm d}

\newcommand{\vp}{v_p}
\newcommand{\vg}{v_G}

\newcommand{\QR}{\mathcal Q}
\newcommand{\PP}{\mathcal P_p}

\newcommand{\Qp}{\mathbb Q_p}
\newcommand{\HH}{\mathcal H_p}

\title{Moments of Ramanujan's Elliptic Functions and Supercongruences I}
\author{Dianbin Bao\\
	\small Department of Mathematics\\
	\small Alvernia University\\
	\small Reading, PA, USA}
\date{19 December 2026}

\begin{document}
	\maketitle

\begin{abstract}
	We study elliptic moments associated with Ramanujan's
	signature-three elliptic function and their connections
	with hypergeometric series and critical values of the
	weight-four CM modular form $g(\tau)=\eta(3\tau)^8$.
	Using Fourier--Legendre expansions, we obtain two
	very-well-poised hypergeometric representations of
	these critical values, of types ${}_7F_6(1)$ and
	${}_5F_4(1)$.
	
	Let $V_p$ and $S_p$ denote the corresponding $p$-term
	truncations. We prove that, for every prime $p\geq7$,
	\[
	p^2V_p\equiv pS_p\equiv a_p(g)\pmod{p^3},
	\]
	where $a_p(g)$ is the $p$-th Fourier coefficient of $g$.
	The proof uses a common terminating Dougall deformation of
	the two truncations and Lagrange interpolation of their
	denominator-cleared polynomials. A coefficientwise reduction
	of the first polynomial controls the second in both prime
	classes. At split primes, symmetric $p$-adic gamma quotients
	identify the normalized truncations with the unit root of
	the Hecke polynomial modulo $p^3$.

	The finite comparison between the two hypergeometric
	truncations reveals an arithmetic counterpart of the
	identities relating their associated elliptic moments.
\end{abstract}

	\tableofcontents

\section{Introduction}\label{sec:introduction}

Moments of complete elliptic integrals provide a rich
source of identities connecting hypergeometric series
with special values of modular $L$-functions.
Classical and generalized elliptic moments have been
studied by Wan~\cite{MR2845511},
Zhou~\cite{MR3231318,MR3266484},
Borwein, Borwein, Glasser, and Wan~\cite{BorweinBorweinGlasserWan2011}, and
Rogers, Wan, and Zucker~\cite{RogersWanZucker2015}.

On the arithmetic side, hypergeometric supercongruences
reveal remarkable connections between truncated
hypergeometric series and arithmetic invariants.
Motivated by the study of hypergeometric families of
Calabi--Yau manifolds,
Rodr\'iguez-Villegas~\cite{RodriguezVillegas2003}
formulated a series of supercongruence conjectures,
which led to subsequent developments by
Mortenson~\cite{Mortenson2003} and others.
In particular, Long, Tu, Yui, and
Zudilin~\cite{MR4330088} established the fourteen
supercongruences conjectured by Rodr\'iguez-Villegas
for rigid hypergeometric Calabi--Yau threefolds.
A closely related direction concerns the arithmetic
counterparts of classical Ramanujan-type hypergeometric
identities, as investigated by van Hamme and
Zudilin~\cite{VanHamme1997,Zudilin2009}.

The use of classical hypergeometric transformation
and evaluation formulas in the study of
supercongruences has been developed by
Long~\cite{Long2011} and
Long and Ramakrishna~\cite{MR3451938}.
Of particular relevance to the present work is
the paper of Li, Long, and Tu~\cite{LiLongTu2022},
which revisits Whipple's ${}_7F_6(1)$ formula
and relates hypergeometric values to periods
of modular forms.
More recently, Allen, Grove, Long, and
Tu~\cite{AGLT2025I,AGLT2025II}, and
Grove, Long, Rosen, and Tu~\cite{GLRT2026III}
have developed the explicit hypergeometric-modularity
method, drawing on Ramanujan's theory of elliptic
functions to alternative bases and techniques from
the classical, finite-field, and $p$-adic settings.
In particular, \cite{GLRT2026III} discusses
hypergeometric representations of the critical values
of the CM modular form $\eta(3\tau)^8$
that also arises in the present paper.

The present paper brings the analytic and arithmetic
aspects of hypergeometric identities together through
the study of elliptic moments associated with
Ramanujan's signature-three elliptic function.
Using Fourier--Legendre expansions, we obtain two
very-well-poised hypergeometric series representing
critical values of the same CM modular form and
establish corresponding supercongruences for their
finite truncations.
A distinctive feature of these truncations is the
presence of summands with negative $p$-adic valuations,
which necessitates suitable normalizations and
additional cancellation arguments.

We use the standard notation
\[
{}_rF_s\left(
\begin{matrix}
	a_1,\ldots,a_r\\
	b_1,\ldots,b_s
\end{matrix};z
\right)
=
\sum_{k=0}^{\infty}
\frac{(a_1)_k\cdots(a_r)_k}
{(b_1)_k\cdots(b_s)_k}
\frac{z^k}{k!},
\]
where $(a)_0=1$ and
$(a)_k=a(a+1)\cdots(a+k-1)$ for $k\ge1$.
Put
\begin{equation}\label{eq:intro:F}
	F(x)={}_2F_1\!\left(
	\begin{matrix}\frac13,\frac23\\1\end{matrix};x
	\right),
	\qquad 0\le x<1,
\end{equation}
and consider the cubic mixed moment
\begin{equation}\label{eq:intro:J}
	J=\int_0^1 F(x)^2F(1-x)\,dx.
\end{equation}

The moment $J$ is closely related to the
weight-four CM modular form of level nine
\begin{equation}\label{eq:intro:g}
	g(\tau)=\eta(3\tau)^8
	=\sum_{n\ge1}a_n(g)q^n,
	\qquad q=e^{2\pi i\tau}.
\end{equation}
Indeed, we have the period identity
\begin{equation}\label{eq:intro:period}
	J=\frac32\int_0^1 F(t^3)^2\,dt
	=\frac92 L(g,1).
\end{equation}
Here the quadratic moment is evaluated using
Ramanujan's signature-three modular parametrization,
while the cubic mixed moment is evaluated independently
using Legendre-function methods.
These evaluations connect distinct elliptic moments
with the critical values of the same modular form.

On the hypergeometric side, the Fourier--Legendre
expansion of the integrand in \eqref{eq:intro:J}
yields a very-well-poised ${}_7F_6(1)$ representation
with rational summands
\begin{equation}\label{eq:intro:V}
	h_k=\frac{4k+1}{(3k+1)(6k+1)^2}
	\frac{\binom{2k}{k}^3}{\binom{6k}{3k}}.
\end{equation}
For each prime $p\ge7$, let
\begin{equation}\label{eq:intro:Vp}
	V_p=\sum_{k=0}^{p-1}h_k.
\end{equation}

A second Fourier--Legendre projection, obtained
by pairing the same symmetric product
$F(x)F(1-x)$ with the weight $(1-x)^{-2/3}$,
yields a very-well-poised ${}_5F_4(1)$
representation of the critical periods of $g$.
Its summands and truncations are given by
\begin{equation}\label{eq:intro:S}
	b_k=\frac{(\frac12)_k(\frac13)_k}
	{k!(\frac76)_k},
	\qquad
	s_k=(4k+1)b_k^2,
	\qquad
	S_p=\sum_{k=0}^{p-1}s_k.
\end{equation}
The two families are related term by term by
\begin{equation}\label{eq:intro:ratio}
	h_k=s_k\frac{(\frac16)_k(\frac23)_k}
	{(\frac56)_k(\frac43)_k}.
\end{equation}

Although the two infinite series represent critical periods of
the same modular form, their finite truncations have different
$p$-adic denominator structures. In particular, some summands
have negative $p$-adic valuations, leading to the natural
normalizations $p^2V_p$ and $pS_p$.

Our principal arithmetic result is the unified supercongruence
\begin{equation}
	p^2V_p\equiv pS_p\equiv a_p(g)\pmod{p^3},
	\qquad p\geq 7\,.
\end{equation}

The main idea of the proof is to introduce a common deformation
of the two truncations. Dougall's terminating summation formulas
give exact relations at a common set of interpolation nodes.
After clearing denominators, these relations allow us to compare
the two truncations by polynomial interpolation.

The distinction between split and inert primes in
$\mathbb{Q}(\sqrt{-3})$ arises naturally from this polynomial
approach. At inert primes, both normalized sums vanish modulo
$p^3$. At split primes, their comparison is governed by a
polynomial identity over $\mathbb{F}_p$, while symmetric
$p$-adic gamma quotients connect their common value modulo
$p^3$ with the unit root of the CM Hecke polynomial.

An important feature of our approach is that the finite
comparison is established independently of the CM evaluation.
It thus provides an arithmetic counterpart of the archimedean
identities relating the associated elliptic moments.

The paper is organized into two parts. Part I establishes
the elliptic moment identities and their hypergeometric
representations. Part II develops the arithmetic theory
and proves the supercongruences.

\part{Elliptic Moments and Hypergeometric Representations}

\section{Signature-three elliptic moments and two hypergeometric series}
\label{sec:archimedean}

\subsection{The three moments and their common modular form}
\label{subsec:three-moments}

In addition to the cubic moment $J$ defined in
\eqref{eq:intro:J}, we consider the quadratic moments
\begin{align}
	K&=\int_0^1 F(t^3)^2\,dt,
	\label{eq:arch-K}\\
	I&=\int_0^1 F(t^3)F(1-t^3)\,dt.
	\label{eq:arch-I}
\end{align}
The modular form $g$ defined in \eqref{eq:intro:g}
is a weight-four cusp form of level nine with
complex multiplication by $\mathbb{Q}(\sqrt{-3})$.
As we shall see, two distinct Fourier--Legendre
projections give hypergeometric representations
of periods associated with this modular form.

\subsection{Cubic theta uniformization and modular periods}
\label{subsec:cubic-uniformization}

We use the following convenient representations of
Ramanujan's cubic theta functions:
\begin{equation}\label{eq:arch-ABC}
	A(\tau)=\sum_{m,n\in\mathbb Z}q^{m^2+mn+n^2},
	\qquad
	B(\tau)=\frac{\eta(\tau)^3}{\eta(3\tau)},
	\qquad
	C(\tau)=3\frac{\eta(3\tau)^3}{\eta(\tau)},
\end{equation}
where $q=e^{2\pi i\tau}$. These correspond to the
cubic theta functions $a(q)$, $b(q)$, and $c(q)$
of \cite[(2.2)--(2.4)]{BerndtBhargavaGarvan1995}.
The eta-product representations of $B$ and $C$
are given in
\cite[Proposition~2.2]{BorweinBorweinGarvan1994}.

The classical cubic theta identity and
hypergeometric inversion formula yield
\begin{equation}\label{eq:arch-cubic}
	A^3=B^3+C^3,
	\qquad
	x=\frac{C^3}{A^3},
	\qquad
	F(x)=A,
\end{equation}
where $x=x(\tau)$. See
\cite[Theorem~2.2 and Lemma~2.6]
{BerndtBhargavaGarvan1995}.

On the positive imaginary axis, $\tau=iy$,
the parameter $x$ lies in $(0,1)$.
The signature-three nome inversion formula
\cite[(1.7), Lemma~2.9]{BerndtBhargavaGarvan1995}
and the differential identity
\cite[(4.4)]{BerndtBhargavaGarvan1995}
give
\begin{equation}\label{eq:arch-nome}
	y=\frac{F(1-x)}{\sqrt3 F(x)},
	\qquad
	\frac{dy}{dx}
	=-\frac{1}{2\pi x(1-x)F(x)^2}.
\end{equation}
Equivalently,
\[
\frac{1}{2\pi i}\frac{dx}{d\tau}
=x(1-x)A(\tau)^2.
\]

Finally, the eta-product expressions in
\eqref{eq:arch-ABC}, together with
\eqref{eq:arch-cubic}, imply
\begin{equation}\label{eq:arch-geta}
	g(\tau)=\frac{BC^3}{27}
	=\frac1{27}x(1-x)^{1/3}F(x)^4.
\end{equation}

\begin{proposition}[Two modular period integrals]\label{prop:arch-modular}
	With the preceding normalization,
	\begin{align}
		L(g,1)&=\frac1{27}\int_0^1\frac{F(x)^2}{(1-x)^{2/3}}\dd x,\label{eq:arch-L1}\\
		L(g,2)&=\frac{2\pi}{27\sqrt3}\int_0^1\frac{F(x)F(1-x)}{(1-x)^{2/3}}\dd x.\label{eq:arch-L2}
	\end{align}
	Consequently,
	\begin{equation}\label{eq:arch-KI-L}
		K=3L(g,1),\qquad I=\frac{9\sqrt3}{2\pi}L(g,2).
	\end{equation}
\end{proposition}

\begin{proof}
	The Mellin representation of $L(g,s)$ is
	\[
	L(g,s)=\frac{(2\pi)^s}{\Gamma(s)}
	\int_0^\infty y^{s-1}g(iy)\,dy.
	\]
	Using \eqref{eq:arch-nome} and
	\eqref{eq:arch-geta}, and noting that
	$x$ decreases from $1$ to $0$ as
	$y$ increases from $0$ to $\infty$, we obtain
	\begin{align*}
		L(g,1)
		&=2\pi\int_0^\infty g(iy)\,dy\\
		&=\frac1{27}\int_0^1
		\frac{F(x)^2}{(1-x)^{2/3}}\,dx.
	\end{align*}
	Similarly, the additional factor
	\[
	y=\frac{F(1-x)}{\sqrt3 F(x)}
	\]
	in the Mellin integral for $L(g,2)$ gives
	\[
	L(g,2)=\frac{2\pi}{27\sqrt3}
	\int_0^1
	\frac{F(x)F(1-x)}{(1-x)^{2/3}}\,dx.
	\]
	This proves \eqref{eq:arch-L1} and
	\eqref{eq:arch-L2}.
	
	To obtain the first moment identity, we use
	Ramanujan's cubic transformation
	\cite[Corollary~2.4]{BerndtBhargavaGarvan1995}:
	\begin{equation}\label{eq:arch-cubic-transform}
		F\left(
		1-\left(\frac{1-t}{1+2t}\right)^3
		\right)
		=(1+2t)F(t^3).
	\end{equation}
	The transformation holds throughout	$0\le t<1$, and the endpoint $t=1$ is handled by an improper limit.
	Under the substitution
	\[
	x=1-\left(\frac{1-t}{1+2t}\right)^3,
	\]
	we have
	\[
	\frac{dx}{dt}
	=\frac{9(1-t)^2}{(1+2t)^4},
	\qquad
	(1-x)^{-2/3}\,dx
	=\frac9{(1+2t)^2}\,dt.
	\]
	The substitution maps $[0,1]$ onto itself.
	Consequently,
	\begin{align*}
		L(g,1)
		&=\frac1{27}\int_0^1
		(1+2t)^2F(t^3)^2
		\frac9{(1+2t)^2}\,dt\\
		&=\frac13\int_0^1F(t^3)^2\,dt
		=\frac13K.
	\end{align*}
	
	Finally, substituting $x=t^3$ in the
	definition of $I$ gives
	\[
	I=\frac13\int_0^1
	x^{-2/3}F(x)F(1-x)\,dx.
	\]
	Replacing $x$ by $1-x$, we obtain
	\begin{equation}\label{eq:arch-Iweighted}
		I=\frac13\int_0^1
		\frac{F(x)F(1-x)}{(1-x)^{2/3}}\,dx.
	\end{equation}
	Comparing this expression with
	\eqref{eq:arch-L2} yields
	\[
	I=\frac{9\sqrt3}{2\pi}L(g,2).
	\]
\end{proof}

\subsection{The period relation and the original cubic moment}
\label{subsec:arch-common-period}

The critical values of the CM modular form
$g(\tau)=\eta(3\tau)^8$ admit explicit evaluations;
see also the work of Li, Long, and
Tu~\cite{MR3848417} and Grove, Long, Rosen, and
Tu~\cite[Theorem~A.2.1]{GLRT2026III}.
In particular, Zudilin~\cite[Remark~3]{Zudilin2018}
records
\[
L(g,2)=\frac{\Gamma(\frac13)^9}{96\pi^4},
\qquad
L(g,3)=\frac{\Gamma(\frac13)^9}
{144\sqrt3\,\pi^3}.
\]
On the other hand, the transformation formula
for Dedekind's eta function gives
\[
g\left(-\frac1{9\tau}\right)
=81\tau^4g(\tau).
\]
Hence the completed $L$-function
\[
\Lambda(g,s)=
\left(\frac3{2\pi}\right)^s
\Gamma(s)L(g,s)
\]
satisfies
$\Lambda(g,s)=\Lambda(g,4-s)$.
In particular,
\begin{equation}\label{eq:arch-L3}
	L(g,3)=\frac{2\pi^2}{9}L(g,1)
	=\frac{\Gamma(\frac13)^9}
	{144\sqrt3\,\pi^3}.
\end{equation}
Comparing the critical values yields
\begin{equation}\label{eq:arch-L2-L1}
	L(g,2)=\frac{\pi}{\sqrt3}L(g,1).
\end{equation}
Thus Proposition~\ref{prop:arch-modular} implies
\[
I=\frac{9\sqrt3}{2\pi}L(g,2)
=\frac92L(g,1)
=\frac32K.
\]

We next consider the cubic mixed moment $J$. Recall that the Legendre function of the first kind $P_\nu$, normalized by $P_\nu(1)=1$, has the classical hypergeometric representation
\[
P_\nu(z)
={}_2F_1\left(-\nu,\nu+1;1;
\frac{1-z}{2}\right),
\qquad -1<z<1.
\]
In particular,
\[
F(x)=P_{-1/3}(1-2x).
\]
The substitution $u=1-2x$ gives
\[
J=\frac12\int_{-1}^1
P_{-1/3}(u)^2P_{-1/3}(-u)\,du.
\]
Specializing Zhou's generalized Clebsch--Gordan
integral \cite{MR3231318} to $\nu=-1/3$ yields
\[
J=\frac{\pi\Gamma(\frac13)\Gamma(\frac12)}
{3\Gamma(\frac23)^2\Gamma(\frac56)^3}.
\]
By the gamma duplication and reflection formulas,
\begin{equation}\label{eq:arch-Jgamma}
	J=\frac{\Gamma(\frac13)^4}
	{6\Gamma(\frac23)^5}
	=\frac{3\sqrt3}{64\pi^5}
	\Gamma\left(\frac13\right)^9.
\end{equation}

Comparing the evaluation of $J$ in
\eqref{eq:arch-Jgamma} with
\eqref{eq:arch-L3}, we obtain
\[
J=\frac92 L(g,1).
\]
Combining this with Proposition~\ref{prop:arch-modular}
and the critical value relation \eqref{eq:arch-L2-L1},
we conclude that
\begin{equation}\label{eq:arch-period-identity}
	J=I=\frac32K=\frac92L(g,1)
	=\frac{9\sqrt3}{2\pi}L(g,2).
\end{equation}
The identity $J=I$ is established here by comparing
special value evaluations. It would be desirable to
find an intrinsic proof that reveals the underlying
connection between these two elliptic moments,
without relying on their separate evaluations.

\subsection{First hypergeometric series: the cubic moment and ${}_7F_6(1)$}
\label{subsec:arch-7f6}

We begin by deriving a hypergeometric series
representation of the cubic mixed moment $J$
through a Fourier--Legendre expansion.
Let $P_n$ denote the Legendre polynomial of
degree $n$. The symmetric product admits
the even expansion
\begin{equation}\label{eq:arch-FL-product}
	F(x)F(1-x)
	=\sum_{k=0}^{\infty}c_{2k}P_{2k}(2x-1),
\end{equation}
where the coefficients, obtained from Zhou's
generalized Clebsch--Gordan integral
\cite{MR3231318}, are
\begin{equation}\label{eq:arch-FL-coeff}
	c_{2k}=\frac32(4k+1)
	\frac{(\frac12)_k^2(\frac13)_k(\frac23)_k}
	{(k!)^2(\frac56)_k(\frac76)_k}.
\end{equation}
See also \cite{MR4480299} for the corresponding Fourier--Legendre expansion.
We use the classical Legendre integral
\begin{equation}\label{eq:arch-Legendre-integral}
	\int_0^1
	{}_2F_1(a,1-a;1;x)P_n(2x-1)\,dx
	=
	\frac{\sin(\pi a)}
	{\pi(n+a)(n+1-a)},
\end{equation}
valid for $0<a<1$ and $n\geq 0$.
This follows from the order-zero case of
Dougall's expansion and Legendre orthogonality;
see \cite[\S3.10, Eq.~(6), p.~167]{MR698779}.

Specializing \eqref{eq:arch-Legendre-integral}
to $a=1/3$ and $n=2k$, we obtain
\begin{equation}\label{eq:arch-Legendre-special}
	\int_0^1 F(x)P_{2k}(2x-1)\,dx
	=\frac{9\sqrt3}{4\pi(3k+1)(6k+1)}.
\end{equation}

Using \eqref{eq:arch-FL-coeff} and
\eqref{eq:arch-Legendre-special}, we obtain
\begin{equation}\label{eq:arch-J7F6}
	J=\frac{27\sqrt3}{8\pi}
	\sum_{k=0}^{\infty}h_k,
\end{equation}
where
\begin{equation}\label{eq:arch-tk}
h_k=(4k+1)
		\frac{
			(\frac12)_k^2(\frac13)_k^2
			(\frac23)_k(\frac16)_k
		}{
			(k!)^2(\frac56)_k(\frac76)_k^2(\frac43)_k
		}=\frac{4k+1}{(3k+1)(6k+1)^2}
		\frac{\binom{2k}{k}^3}{\binom{6k}{3k}}.
	\end{equation}
The factors $(3k+1)^{-1}$ and $(6k+1)^{-1}$
arise naturally from the Legendre integral
\eqref{eq:arch-Legendre-special}. These
denominators, together with the additional
factor $(6k+1)^{-1}$ in the binomial
representation of $h_k$, govern the
$p$-adic valuations studied below. In hypergeometric notation,
\begin{equation}\label{eq:arch-7F6}
	\sum_{k=0}^{\infty}h_k
	={}_7F_6\left[
	\begin{matrix}
		\frac54,\frac12,\frac12,\frac13,
		\frac13,\frac23,\frac16\\
		\frac14,1,\frac56,\frac76,
		\frac76,\frac43
	\end{matrix};1
	\right].
\end{equation}

Combining \eqref{eq:arch-J7F6} with the
period identities \eqref{eq:arch-period-identity},
we obtain the hypergeometric representations
\[
L(g,1)=\frac{3\sqrt3}{4\pi}
\sum_{k=0}^{\infty}h_k,
\qquad
L(g,2)=\frac34
\sum_{k=0}^{\infty}h_k.
\]
The arithmetic truncation $V_p$ introduced
earlier is obtained by retaining the first
$p$ terms of this series:
\[
V_p=\sum_{k=0}^{p-1}h_k.
\]
Thus the truncated hypergeometric series
appearing in our supercongruences arises
naturally from a series representation
of the critical periods of $g$.

\subsection{Second hypergeometric series:
	a weighted projection and ${}_5F_4(1)$}
\label{subsec:arch-5f4}

We now derive a second hypergeometric series
representation of the critical periods of $g$
by pairing the Fourier--Legendre expansion
\eqref{eq:arch-FL-product} with the weight
$(1-x)^{-2/3}$. By
\eqref{eq:arch-Iweighted},
\begin{equation}\label{eq:arch-W}
	\mathcal W:=
	\int_0^1 F(x)F(1-x)(1-x)^{-2/3}\dd x
	=3I.
\end{equation}

\begin{lemma}[Weighted Legendre projection]
	\label{lem:arch-weight}
	For every integer $m\geq 0$,
	\begin{equation}\label{eq:arch-weight}
		\int_0^1 (1-x)^{-2/3}P_m(2x-1)\dd x
		=3\frac{(\frac23)_m}{(\frac43)_m}.
	\end{equation}
	In particular, for $m=2k$,
	\begin{equation}\label{eq:arch-evenweight}
		\int_0^1 (1-x)^{-2/3}P_{2k}(2x-1)\dd x
		=3\frac{(\frac13)_k(\frac56)_k}
		{(\frac23)_k(\frac76)_k}.
	\end{equation}
\end{lemma}

\begin{proof}
	Using the hypergeometric representation
	\[
	P_m(2x-1)=(-1)^m
	{}_2F_1(-m,m+1;1;x),
	\]
	we integrate the terminating series termwise.
	The beta integral and Chu--Vandermonde's
	identity \cite{MR1688958} give
	\begin{align*}
		&\int_0^1(1-x)^{-2/3}P_m(2x-1)\dd x\\
		&\quad=
		3(-1)^m
		{}_2F_1\left[
		\begin{matrix}
			-m,m+1\\ \frac43
		\end{matrix};1
		\right]\\
		&\quad=
		3(-1)^m
		\frac{(\frac13-m)_m}{(\frac43)_m}\\
		&\quad=
		3\frac{(\frac23)_m}{(\frac43)_m}.
	\end{align*}
	
	For $m=2k$, the duplication formula
	\[
	(a)_{2k}
	=2^{2k}\left(\frac a2\right)_k
	\left(\frac{a+1}{2}\right)_k
	\]
	gives
	\[
	\frac{(\frac23)_{2k}}{(\frac43)_{2k}}
	=
	\frac{
		2^{2k}(\frac13)_k(\frac56)_k
	}{
		2^{2k}(\frac23)_k(\frac76)_k
	}
	=
	\frac{(\frac13)_k(\frac56)_k}
	{(\frac23)_k(\frac76)_k}.
	\]
	This proves \eqref{eq:arch-evenweight}.
\end{proof}

Combining \eqref{eq:arch-FL-coeff}
with \eqref{eq:arch-evenweight}, we obtain
\begin{equation}\label{eq:arch-Wsum}
	\mathcal W=\frac92\sum_{k=0}^{\infty}s_k,
	\qquad
	s_k=(4k+1)
	\frac{(\frac12)_k^2(\frac13)_k^2}
	{(k!)^2(\frac76)_k^2}.
\end{equation}
The resulting hypergeometric series is
\begin{equation}\label{eq:arch-5F4}
	S:=\sum_{k=0}^{\infty}s_k
	={}_5F_4\left[
	\begin{matrix}
		\frac54,\frac12,\frac12,\frac13,\frac13\\
		\frac14,1,\frac76,\frac76
	\end{matrix};1
	\right].
\end{equation}
Since $\mathcal W=3I=\frac92S$, we obtain
$I=\frac32S$. Combining this with
\eqref{eq:arch-KI-L} and
\eqref{eq:arch-period-identity}, we conclude
that
\begin{equation}\label{eq:arch-Speriod}
	S=K=3L(g,1),\qquad
	I=J=\frac32S,\qquad
	L(g,2)=\frac{\pi}{3\sqrt3}S.
\end{equation}

The arithmetic truncations $V_p$ and $S_p$
introduced earlier are obtained by retaining
the first $p$ terms of the respective
hypergeometric series. Thus both arise
naturally from representations of the
critical periods of $g$, through two
different Fourier--Legendre pairings of
the same symmetric product $F(x)F(1-x)$.

In particular, the infinite series satisfy
\begin{equation}\label{eq:arch-analytic-bridge}
	\sum_{k=0}^{\infty}h_k
	=\frac{4\pi}{9\sqrt3}
	\sum_{k=0}^{\infty}s_k.
\end{equation}
The summands are also related by the
exact identity
\begin{equation}\label{eq:arch-termwise}
	h_k=s_k
	\frac{(\frac23)_k(\frac16)_k}
	{(\frac56)_k(\frac43)_k}.
\end{equation}

For comparison, Grove, Long, Rosen, and
Tu~\cite[Section~6]{GLRT2026III} obtain alternative
hypergeometric representations of the same critical
value $L(g,1)$ in terms of linear combinations
of ${}_4F_3(1)$ values.

These analytic and termwise identities
motivate the comparison of the finite
truncations with the Fourier coefficients
$a_p(g)$. The denominators in $h_k$ and
$s_k$ lead to the distinct $p$-adic
normalizations $p^2V_p$ and $pS_p$.
The corresponding supercongruences,
however, require additional arithmetic
arguments, developed in the following
sections.

\part{Supercongruences and Their Proofs}
\label{part:supercongruences}

\noindent
The archimedean identities of Part~I give two hypergeometric
representations of periods of the CM modular form
$g(\tau)=\eta(3\tau)^8$. We now investigate their finite truncations
$V_p$ and $S_p$. These sums have different singular denominator
structures, even though they arise from related periods.
We retain $b_k,s_k,h_k,S_p,V_p$ from Part~I and put
\[
R_k=\frac{(\frac16)_k(\frac23)_k}{(\frac56)_k(\frac43)_k},
\qquad h_k=s_kR_k\,.
\]
The termwise relation is \eqref{eq:arch-termwise}.
Throughout the arithmetic sections $p\geq7$ is prime, $v_p$ is
 the normalized $p$-adic valuation on $\mathbb Q$, and
 $\mathbb Z_p$ is the ring of $p$-adic integers. A congruence
 $A\equiv B\pmod{p^r}$ means $A-B\in p^r\mathbb Z_p$;
 it does not require every individual summand to be integral.

We first recall the CM Fourier-coefficient formula and its local
unit-root interpretation in Section~\ref{subsec:CM-coefficients}.
Section~\ref{sec:common} develops a common terminating Dougall
deformation; Section~\ref{sec:comparison} uses the associated
polynomials and Lagrange interpolation to treat both prime classes.
The remaining split-prime evaluation in
Section~\ref{sec:fivefour-strong} uses symmetric $p$-adic gamma quotients.

\section{Fourier coefficients of the CM modular form}
\label{subsec:CM-coefficients}

\subsection{Global CM coefficients}

We collect the arithmetic properties of the
Fourier coefficients of
\[
g(\tau)=\eta(3\tau)^8
=\sum_{n\geq1}a_n(g)q^n,
\qquad q=e^{2\pi i\tau},
\]
which will be used in both hypergeometric
supercongruences.

The form $g$ is a normalized weight-four
newform of level nine with complex
multiplication by $\mathbb Q(\sqrt{-3})$.
Its Fourier coefficients can be described
using the CM elliptic curve
\[
E:\qquad y^2=x^3+1.
\]
For every prime $p>3$, let
\[
a_p(E)=p+1-\#E(\mathbb F_p)
\]
be its Frobenius trace.

The classical theory of cubic Jacobi sums \cite{MR1625181}
gives the following evaluation:
\[
a_p(E)=
\begin{cases}
	0,
	&p\equiv5\pmod6,\\[4pt]
	2u,
	&p\equiv1\pmod6,
\end{cases}
\]
where in the split case
\[
p=u^2+3v^2,
\qquad u\equiv1\pmod3.
\]

The sign of $u$ is determined by the congruence
$a_p(E)\equiv 2\pmod 3$ in the split case.
Indeed, the point $(0,1)$ has order three on $E$,
so $3\mid\#E(\mathbb F_p)$ for $p>3$.
Consequently,
$$
a_p(E)=p+1-\#E(\mathbb F_p)
\equiv p+1\equiv 2\pmod 3
$$
for $p\equiv 1\pmod 3$, and hence $u\equiv 1\pmod 3$.
The Hecke character associated with $g$
is the cube of the CM Hecke character
associated with $E$; see \cite{MR3848417}.
Consequently, if $\alpha_p,\beta_p$
are the Frobenius eigenvalues of $E$,
then
\[
\alpha_p+\beta_p=a_p(E),
\qquad
\alpha_p\beta_p=p,
\]
and
\begin{equation}
	\label{eq:CM-cubic-trace}
	a_p(g)=\alpha_p^3+\beta_p^3
	=a_p(E)^3-3pa_p(E).
\end{equation}

We summarize the resulting coefficient
formula for later use.

\begin{proposition}[CM Fourier coefficients]
	\label{prop:CM-coefficients}
	Let $p\geq7$ be prime. Then
	\begin{equation}
		\label{eq:CM-ap}
		a_p(g)=
		\begin{cases}
			0,
			&p\equiv5\pmod6,\\[4pt]
			2u(u^2-9v^2),
			&p\equiv1\pmod6,
		\end{cases}
	\end{equation}
	where in the second case
	\[
	p=u^2+3v^2,
	\qquad u\equiv1\pmod3.
	\]
\end{proposition}

\begin{proof}
	For $p\equiv5\pmod6$, the prime is inert
	in $\mathbb Q(\sqrt{-3})$, and $a_p(E)=0$.
	Equation~\eqref{eq:CM-cubic-trace} therefore
	gives $a_p(g)=0$.
	
	For $p\equiv1\pmod6$, we have $a_p(E)=2u$.
	Hence
	\[
	\begin{aligned}
		a_p(g)
		&=a_p(E)^3-3pa_p(E)\\
		&=8u^3-6pu\\
		&=2u(4u^2-3p)\\
		&=2u(u^2-9v^2),
	\end{aligned}
	\]
	where the last equality follows from
	$p=u^2+3v^2$.
\end{proof}

The inert-prime vanishing and the split-prime trace description
will be used to identify the two normalized truncations with $a_p(g)$.

\subsection{Cubic Jacobi sums and the local unit root}
\label{subsec:cm-unit-root}

For the split-prime congruence modulo $p^3$, it is convenient
to work with the unit root of the Hecke polynomial rather
than the explicit integer expression in \eqref{eq:CM-ap}.

\begin{proposition}[The CM unit root]
	\label{prop:cm-unit-root}
	Let $p=6N+1\geq7$ be prime, and let
	$\Gamma_p:\Zp\to\Zp^\times$ denote Morita's
	$p$-adic gamma function \cite{Morita1975}. Put
	\begin{equation}\label{eq:jp}
		j_p=\frac{\Gamma_p(1/3)^2}{\Gamma_p(2/3)}
		\in\Zp^\times\,.
	\end{equation}
	Then we have the identity
	\begin{equation}\label{eq:unit-root-CM}
		a_p(g)=j_p^3+\frac{p^3}{j_p^3}\,.
	\end{equation}
	In particular, $j_p^3$ is the unit root of the
	Hecke polynomial $X^2-a_p(g)X+p^3$, and
	$$
	a_p(g)\equiv j_p^3\pmod{p^3}\,.
	$$
\end{proposition}

\begin{proof}
	Put $K_0=\mathbb Q(\zeta_3)$ and
	$\mathcal O=\mathbb Z[\zeta_3]$.
	Since $p\equiv1\pmod3$, fix an embedding
	$\iota:K_0\hookrightarrow\Qp$.
	Let $\omega:\Fp^\times\to\Zp^\times$
	be the Teichm\"uller character and set
	$$
	\chi=\omega^{-(p-1)/3}\,.
	$$
	Let $\widetilde\chi$ be the corresponding cubic
	character with values in $\mathcal O$, so that
	$\iota\circ\widetilde\chi=\chi$.
	Both characters are extended by zero at zero.
	
	Consider the cubic Jacobi sum
	$$
	\mathcal J
	=\sum_{x\in\Fp}
	\widetilde\chi(x)\widetilde\chi(1-x)
	\in\mathcal O\,.
	$$
	By the classical norm formula for Jacobi sums,
	\begin{equation}\label{eq:jacobi-norm}
		\mathcal J\overline{\mathcal J}=p\,.
	\end{equation}
%
Moreover, putting $\lambda=1-\zeta_3$, we have
$\zeta_3\equiv1\pmod{\lambda}$ and
$3=(1-\zeta_3)(1-\zeta_3^2)\equiv0\pmod{\lambda}$.
Since every nonzero cubic character value reduces to one
modulo $\lambda$, we obtain
$$
\mathcal J\equiv p-2\equiv-1\pmod{\lambda}\,.
$$

Write
$$
p=u^2+3v^2,\qquad u\equiv1\pmod3,
\qquad \alpha=u+v\sqrt{-3}\,.
$$
Then
$$
\mathcal J\overline{\mathcal J}
=\alpha\overline\alpha=p\,.
$$
Since their norms are equal to the rational prime $p$,
both $\mathcal J$ and $\alpha$ are irreducible in
$\mathcal O$.
By unique factorization in $\mathcal O$, we therefore have
$-\mathcal J=\varepsilon\alpha$ or
$-\mathcal J=\varepsilon\overline\alpha$
for some unit $\varepsilon\in\mathcal O^\times$.

As $\sqrt{-3}=1+2\zeta_3\equiv0\pmod{\lambda}$
and $u\equiv1\pmod3$, we have
$$
-\mathcal J\equiv\alpha
\equiv\overline\alpha\equiv1\pmod{\lambda}\,.
$$
It follows that $\varepsilon\equiv1\pmod{\lambda}$.
Among the six units
$$
\mathcal O^\times
=\{\pm1,\pm\zeta_3,\pm\zeta_3^2\},
$$
only $1,\zeta_3,\zeta_3^2$ are congruent to one
modulo $\lambda$. Hence $\varepsilon^3=1$.

On the other hand, by the explicit formula
\eqref{eq:CM-ap} in Proposition~\ref{prop:CM-coefficients},
we have
$$
a_p(g)=2u(u^2-9v^2)
=(u+v\sqrt{-3})^3+(u-v\sqrt{-3})^3
=\alpha^3+\overline\alpha^{\,3}\,.
$$
Cubing the association above and using $\varepsilon^3=1$,
we obtain the exact identity
\begin{equation}\label{eq:jacobi-CM-trace}
	a_p(g)=\alpha^3+\overline\alpha^{\,3}
	=-\mathcal J^3-\overline{\mathcal J}^{\,3}\,.
\end{equation}
	
	We now evaluate $\iota(\mathcal J)$ using the
	Gross--Koblitz formula \cite{MR534763}.
	Choose a primitive $p$th root of unity $\zeta_p$
	and the uniformizer $\pi\in\Qp(\zeta_p)$ satisfying
	$$
	\pi^{p-1}=-p,
	\qquad
	\pi\equiv\zeta_p-1\pmod{\pi^2}\,.
	$$
	For a multiplicative character $\rho$ of $\Fp$,
	write
	$$
	G(\rho)=\sum_{x\in\Fp}\rho(x)\zeta_p^x\,.
	$$
	The Gross--Koblitz formula gives
	$$
	G(\omega^{-a})
	=-\pi^a\Gamma_p\left(\frac{a}{p-1}\right),
	\qquad 1\leq a\leq p-2\,.
	$$
	In particular,
	$$
	G(\chi)=-\pi^{2N}\Gamma_p(1/3),
	\qquad
	G(\chi^2)=-\pi^{4N}\Gamma_p(2/3)\,.
	$$
	By the Gauss--Jacobi relation, we obtain
	\begin{equation}\label{eq:jacobi-local}
		\begin{aligned}
			\iota(\mathcal J)
			&=\frac{G(\chi)^2}{G(\chi^2)}\\
			&=-\frac{\Gamma_p(1/3)^2}{\Gamma_p(2/3)}
			=-j_p\,.
		\end{aligned}
	\end{equation}
	The norm identity \eqref{eq:jacobi-norm} therefore
	implies
	\begin{equation}\label{eq:jacobi-conjugate}
		\iota(\overline{\mathcal J})=-\frac{p}{j_p}\,.
	\end{equation}
	Applying $\iota$ to \eqref{eq:jacobi-CM-trace},
	we conclude that
	$$
	a_p(g)=j_p^3+\frac{p^3}{j_p^3}\,.
	$$
	Since $j_p\in\Zp^\times$, the two roots of the
	Hecke polynomial have $p$-adic valuations zero
	and three, respectively. The claimed congruence
	follows immediately.
\end{proof}

Thus the task of the hypergeometric argument in the
split case is to approximate the unit root $j_p^3$
modulo $p^3$.

\section{Common terminating Dougall deformations}\label{sec:common}
Throughout the remainder of the paper, put $m=(p-1)/2$.
We state the principal arithmetic result in the notation of Part~I.

\begin{theorem}\label{thm:main}
For every prime $p\ge7$,
\begin{equation}\label{eq:main-supercongruence}
 p^2V_p\equiv pS_p\equiv a_p(g)\pmod{p^3}\,.
\end{equation}
In particular, if $p\equiv5\pmod6$, then
$S_p\equiv0\pmod{p^2}$ and $p^2V_p\equiv0\pmod{p^3}$.
\end{theorem}

We first establish the finite comparison between the normalized sums
without using the CM coefficient formula. The exact terminating
evaluations below give the relation that will control the two
denominator-cleared polynomials.
\subsection{Two rational functions and their exact terminating values}
The relation $h_k=s_kR_k$ suggests deforming the parameters shared by
the two summands, leaving $R_k$ unchanged. We replace the two copies
of $1/3$ in $s_k$ by $(1-t)/3$ and $(1+t)/3$ and make the
corresponding well-poised shifts of their denominator parameters.
The deformation is symmetric in $t$, and at $t=3n+1$ one of the
numerator parameters becomes $-n$, making the series terminate.
Let
\begin{equation}\label{eq:w}
 w_k(t)=(4k+1)\frac{(1/2)_k^2((1-t)/3)_k((1+t)/3)_k}
 {(k!)^2((7-2t)/6)_k((7+2t)/6)_k}\,.
\end{equation}
Define
\begin{equation}\label{eq:FG}
	F_p(t)=\sum_{k=0}^{p-1}w_k(t),\qquad
	G_p(t)=\sum_{k=0}^{p-1}R_kw_k(t)\,.
\end{equation}
They are even rational functions, with $F_p(0)=S_p$ and $G_p(0)=V_p$.
For each $0\le n<p$ set
\begin{equation}\label{eq:nodes}
 d_n=3n+1,\qquad x_n=d_n^2,\qquad
 A_n=\frac{(3/2)_n(2/3)_n}{n!(1/6)_n}\,.
\end{equation}

\begin{lemma}\label{lem:nodal}
For every $0\le n<p$, the exact identities
$$
 F_p(d_n)=A_n,\qquad G_p(d_n)=\frac{A_n}{d_n}
$$
hold over $\mathbb Q$. In particular, $F_p(d_n)=d_nG_p(d_n)$.
\end{lemma}
\begin{proof}
At $t=d_n$, the two varying numerator parameters become $-n$ and $n+2/3$,
and the corresponding denominator parameters are $5/6-n$ and $n+3/2$.
Therefore both sums terminate at $k=n$; no denominator rising factorial
vanishes, since the varying denominator parameters are nonintegers.

Dougall's terminating very-well-poised $\F{5}{4}$ summation \cite[Corollary~3.5.2]{MR1688958} is
\begin{equation}\label{eq:dougall5}
 {}_5F_4\!\left[\begin{matrix}a,1+a/2,b,c,-n\\
 a/2,1+a-b,1+a-c,1+a+n\end{matrix};1\right]
 =\frac{(1+a)_n(1+a-b-c)_n}{(1+a-b)_n(1+a-c)_n}\,.
\end{equation}
Here $4k+1=(5/4)_k/(1/4)_k$. Taking $a=b=1/2$ and $c=n+2/3$ yields
$$
 F_p(d_n)=\frac{(3/2)_n(1/3-n)_n}{n!(5/6-n)_n}=A_n,
$$
where we used $(z-n)_n=(-1)^n(1-z)_n$ twice.

For the companion sum use Dougall's balanced terminating $\F{7}{6}$ summation \cite[Theorem~3.5.1]{MR1688958}
\begin{align}
 &{}_7F_6\!\left[\begin{matrix}a,1+a/2,b,c,d,e,-n\\
 a/2,1+a-b,1+a-c,1+a-d,1+a-e,1+a+n\end{matrix};1\right]\notag\\
 &\qquad=\frac{(1+a)_n(1+a-b-c)_n(1+a-b-d)_n(1+a-c-d)_n}
 {(1+a-b)_n(1+a-c)_n(1+a-d)_n(1+a-b-c-d)_n},
 \label{eq:dougall7}
\end{align}
where $e=1+2a+n-b-c-d$. In this case take
$a=b=1/2$, $c=1/6$, $d=2/3$ and $e=n+2/3$.
The balancing condition holds since
$1+2a+n-b-c-d=n+2/3$. The denominator parameters, apart from $1/4$, are
$1,4/3,5/6,5/6-n,n+3/2$; these are precisely the parameters in the
summand $R_kw_k(d_n)$, with the additional $k!$ supplied by the
hypergeometric definition. Formula \eqref{eq:dougall7} gives
$$
 G_p(d_n)=
 \frac{(3/2)_n(5/6)_n(1/3)_n(2/3)_n}
 {n!(4/3)_n(5/6)_n(1/6)_n}
 =A_n\frac{(1/3)_n}{(4/3)_n}
 =\frac{A_n}{3n+1}\,.
$$
\end{proof}
\subsection{The Gauss-valuation approximation}
For a nonzero polynomial $f(t)=\sum_j c_jt^j$ over $\Qp$,
define the Gauss valuation 
\[
v_G(f)=\min_j v_p(c_j)\,,
\]
and extend it to rational functions by
$v_G(f/g)=v_G(f)-v_G(g)$, with $v_G(0)=+\infty$.

To compute the Gauss valuation of $w_k(t)$, we examine
the individual factors in \eqref{eq:w}.
For $0\leq k<p$, the factorial $k!$ is a $p$-adic unit.
Since
$$
(1/2)_k=2^{-k}\prod_{j=0}^{k-1}(2j+1)\,,
$$
we have
$$
\vp((1/2)_k)=
\begin{cases}
	0, & k\leq m,\\
	1, & k>m.
\end{cases}
$$
Moreover, every affine factor involving $t$ in the
numerator and denominator of $w_k(t)$ has Gauss
valuation zero, since its coefficients are $p$-integral
and its coefficient of $t$ is a $p$-adic unit.
Consequently,
\begin{equation}\label{eq:gauss-term}
	\vg(w_k(t))=\vp(4k+1)+2\cdot\mathbf{1}_{k>m}\,.
\end{equation}
It follows that
\begin{equation}\label{eq:gauss-truncation}
	F_p(t)\equiv\sum_{k=0}^{m}w_k(t)\pmod{p^2}
\end{equation}
in the Gauss valuation.

This suggests replacing one of the numerator parameters
$1/2$ by $1/2-p/2=-m$, so that the series terminates
at $k=m$. To preserve the well-poised structure, we
replace the corresponding denominator parameter $1$
by $1+p/2$. Define
$$
\widehat w_k(t)=
w_k(t)\frac{(-m)_kk!}{(1/2)_k(1+p/2)_k}\,,
\qquad
\widehat F_p(t)=\sum_{k=0}^m\widehat w_k(t)\,.
$$
Explicitly,
$$
\widehat w_k(t)=
(4k+1)\frac{(1/2)_k((1-t)/3)_k((1+t)/3)_k(-m)_k}
{k!((7+2t)/6)_k((7-2t)/6)_k(1+p/2)_k}\,.
$$
Thus $\widehat F_p(t)$ is a terminating very-well-poised
${}_5F_4(1)$ series. Applying Dougall's summation
\eqref{eq:dougall5} with
$$
a=\frac12,\qquad b=\frac{1-t}{3},\qquad
c=\frac{1+t}{3},\qquad n=m\,,
$$
and noting that $1+a-b-c=5/6$, we obtain
\begin{equation}\label{eq:hat}
	\widehat F_p(t)=
	\frac{(3/2)_m(5/6)_m}
	{((7-2t)/6)_m((7+2t)/6)_m}\,.
\end{equation}
\begin{lemma}\label{lem:gauss}
	In the Gauss valuation,
	$$
	F_p(t)\equiv\widehat F_p(t)\pmod{p^2}\,.
	$$
\end{lemma}

\begin{proof}
	By \eqref{eq:gauss-truncation}, it suffices to show that
	$$
	\sum_{k=0}^{m}w_k(t)
	\equiv\widehat F_p(t)\pmod{p^2}
	$$
	in the Gauss valuation.	
	
	\medskip
	\noindent
	\textit{The first-order harmonic correction.}
	Recall that $-m=(1-p)/2$. For $0\leq k\leq m$,
	the ratio of the two summands is
	\begin{align*}
		\frac{\widehat w_k(t)}{w_k(t)}
		&=\frac{(-m)_k\,k!}{(1/2)_k(1+p/2)_k}\\
		&=\prod_{j=0}^{k-1}
		\frac{j+(1-p)/2}{j+1/2}
		\frac{j+1}{j+1+p/2}\\
		&=\prod_{j=0}^{k-1}
		\frac{1-p/(2j+1)}{1+p/(2j+2)}\,.
	\end{align*}
	Since $2k\leq 2m=p-1$, all the integers
	$1,\ldots,2k$ are $p$-adic units. Consequently,
	\begin{align*}
		\frac{1-p/(2j+1)}{1+p/(2j+2)}
		&\equiv
		\left(1-\frac{p}{2j+1}\right)
		\left(1-\frac{p}{2j+2}\right)\\
		&\equiv
		1-p\left(\frac{1}{2j+1}+\frac{1}{2j+2}\right)
		\pmod{p^2}\,.
	\end{align*}
	Multiplying these congruences and omitting all
	products of two or more correction terms gives
	\begin{align*}
		\frac{\widehat w_k(t)}{w_k(t)}
		&\equiv
		1-p\sum_{j=0}^{k-1}
		\left(\frac{1}{2j+1}+\frac{1}{2j+2}\right)\\
		&=1-pH_{2k}\pmod{p^2}\,,
	\end{align*}
	where $H_r=\sum_{j=1}^r 1/j$ and $H_0=0$.
	
	Since $v_G(w_k(t))\geq0$ for $0\leq k\leq m$,
	multiplication by $w_k(t)$ preserves this congruence.
	Together with the vanishing of the upper tail, this yields
	$$
	F_p(t)-\widehat F_p(t)
	\equiv p\sum_{k=0}^m w_k(t)H_{2k}
	\pmod{p^2}\,.
	$$
	Thus it remains to prove
	$$
	\sum_{k=0}^m w_k(t)H_{2k}\equiv0\pmod p\,.
	$$
	
	\medskip
	\noindent
	\textit{The reflection symmetry of the summands.}
	The very-well-poised structure suggests separating
	the linear factor $4k+1$ from the rising factorials.
	Write
	$$
	w_k(t)=(4k+1)u_k(t)\,.
	$$
	For $0\leq k\leq m$, every factor in $u_k(t)$
	is a Gauss unit. In particular, $u_0(t)=1$,
	and the consecutive-term ratio is
	$$
	Q_t(j)=\frac{u_{j+1}(t)}{u_j(t)}
	=\frac{(j+1/2)^2((j+1/3)^2-t^2/9)}
	{(j+1)^2((j+7/6)^2-t^2/9)}\,.
	$$
	
	Consider the reflection
	$$
	x\longmapsto -x-\frac32\,.
	$$
	Under this reflection, the four linear expressions
	in the consecutive-term ratio are interchanged
	according to
	\begin{align*}
		x+\frac12&\longmapsto -(x+1),\\
		x+1&\longmapsto -\left(x+\frac12\right),\\
		x+\frac13&\longmapsto -\left(x+\frac76\right),\\
		x+\frac76&\longmapsto -\left(x+\frac13\right).
	\end{align*}
	Since these expressions occur through their squares,
	the numerator and denominator of $Q_t(x)$
	are interchanged. Hence we have the exact identity
	$$
	Q_t(x)Q_t\left(-x-\frac32\right)=1\,.
	$$
	
	Now observe that
	$$
	m-1=\frac{p-3}{2}\equiv-\frac32\pmod p\,.
	$$
	Thus the involution
	$$
	j\longmapsto m-1-j
	$$
	preserves the index set $\{0,\ldots,m-1\}$
	and coincides modulo $p$ with the preceding reflection.
	It follows that
	$$
	Q_t(j)Q_t(m-1-j)\equiv1\pmod p
	$$
	for every $0\leq j<m$.
	
	If the involution has a fixed index, it reduces
	to $-3/4$ modulo $p$. Direct substitution gives
	$$
	Q_t(-3/4)=1\,.
	$$
	Consequently, all factors in the product
	$$
	u_m(t)=\prod_{j=0}^{m-1}Q_t(j)
	$$
	cancel in pairs modulo $p$, with a possible fixed
	factor equal to one. We conclude that
	$$
	u_m(t)\equiv1\pmod p\,.
	$$
	
	More generally, for any $0\leq k\leq m$,
	we have the exact identity
	$$
	\frac{u_m(t)}{u_{m-k}(t)}
	=\prod_{j=m-k}^{m-1}Q_t(j)\,.
	$$
	Reflecting the indices on the right-hand side
	gives
	\begin{align*}
		\frac{u_m(t)}{u_{m-k}(t)}
		&=\prod_{j=0}^{k-1}Q_t(m-1-j)\\
		&\equiv\prod_{j=0}^{k-1}Q_t(j)^{-1}\\
		&=u_k(t)^{-1}\pmod p\,.
	\end{align*}
	Since $u_m(t)\equiv1\pmod p$ and all the
	$u_k(t)$ under consideration are Gauss units,
	we therefore obtain
	$$
	u_{m-k}(t)\equiv u_k(t)\pmod p\,.
	$$
	
	Finally, using $2m=p-1$, we have
	$$
	4(m-k)+1=2p-(4k+1)\equiv-(4k+1)\pmod p\,.
	$$
	Combining this with the reflection symmetry of
	$u_k(t)$ yields
	$$
	w_{m-k}(t)\equiv-w_k(t)\pmod p\,.
	$$
	
	\medskip
	\noindent
	\textit{Cancellation of the harmonic correction.}
	By pairing the terms indexed by $j$ and $p-j$,
	we obtain
	$$
	H_{p-1}=\sum_{j=1}^{p-1}\frac1j\equiv0\pmod p\,.
	$$
	More generally, for $0\leq r\leq p-1$,
	\begin{align*}
		H_{p-1-r}
		&=H_{p-1}-\sum_{j=p-r}^{p-1}\frac1j\\
		&=H_{p-1}-\sum_{j=1}^r\frac1{p-j}\\
		&\equiv H_r\pmod p\,.
	\end{align*}
	Taking $r=2k$ and recalling that $2m=p-1$, we obtain
	$$
	H_{2(m-k)}\equiv H_{2k}\pmod p\,.
	$$
	
	The reflection $k\mapsto m-k$ therefore preserves
	the harmonic factor and reverses the sign of the
	hypergeometric summand. It follows that
	\begin{align*}
		\sum_{k=0}^m w_k(t)H_{2k}
		&=\sum_{k=0}^m w_{m-k}(t)H_{2(m-k)}\\
		&\equiv-\sum_{k=0}^m w_k(t)H_{2k}
		\pmod p\,.
	\end{align*}
	Since $p$ is odd, we conclude that
	$$
	\sum_{k=0}^m w_k(t)H_{2k}\equiv0\pmod p\,.
	$$

Substituting this into the first-order congruence gives
\begin{equation}\label{eq:gauss-lower}
	\sum_{k=0}^{m}w_k(t)
	\equiv\widehat F_p(t)\pmod{p^2}
\end{equation}
in the Gauss valuation. Combining this with
\eqref{eq:gauss-truncation} completes the proof.
\end{proof}

\section{Denominator clearing and finite comparison}\label{sec:comparison}

\subsection{Denominator clearing in both prime classes}
\label{sec:denom}

The Gauss-valuation congruence established in Lemma~\ref{lem:gauss}
is a congruence between rational functions. In particular,
it need not survive specialization at a parameter where
some denominator factors acquire positive $p$-adic valuation.

To overcome this difficulty, we multiply the two deformed
hypergeometric sums by their common denominator.
The resulting polynomials will allow us to convert the
Gauss-valuation congruence into a coefficientwise congruence,
and hence to specialize at the interpolation nodes.

Since both deformations are even functions of $t$,
it is natural to introduce the polynomial variable $X=t^2$.
Define
\begin{align}
	D_p(X)
	&=\prod_{j=0}^{p-2}
	\left(1-\frac{4X}{(6j+7)^2}\right),\notag\\
	L_p(X)
	&=\prod_{j=0}^{m-1}
	\left(1-\frac{4X}{(6j+7)^2}\right),
	\qquad
	U_p(X)=\prod_{j=m}^{p-2}
	\left(1-\frac{4X}{(6j+7)^2}\right),
	\label{eq:blocks}
\end{align}
so that $D_p(X)=L_p(X)U_p(X)$.

The decomposition at $m=(p-1)/2$ is motivated by
the terminating Dougall evaluation \eqref{eq:hat}:
its denominator corresponds precisely to the lower block
$L_p(X)$.

We now introduce the normalized polynomials
\begin{equation}\label{eq:polys}
	\PP(X)=pD_p(X)F_p(\sqrt X),
	\qquad
	\HH(X)=p^2D_p(X)G_p(\sqrt X)\,.
\end{equation}

Here the square-root notation denotes the substitution
$X=t^2$ into an even rational function, rather than a
choice of an algebraic square root. Indeed, expanding
the paired rising factorials in the expression for
$w_k(t)$ in \eqref{eq:w} gives
$$
w_k(\sqrt X)
=s_k\prod_{j=0}^{k-1}
\frac{1-X/(3j+1)^2}{1-4X/(6j+7)^2}\,.
$$
Consequently, multiplication by $D_p(X)$ gives
$$
D_p(X)w_k(\sqrt X)
=s_k
\prod_{j=0}^{k-1}
\left(1-\frac{X}{(3j+1)^2}\right)
\prod_{j=k}^{p-2}
\left(1-\frac{4X}{(6j+7)^2}\right)\,.
$$

The first product contains $k$ linear factors and
the second contains $p-1-k$ linear factors.
Thus each denominator-cleared summand is a polynomial
of degree at most $p-1$. Since multiplication by $R_k$
does not change its degree in $X$, we obtain
$$
\PP,\HH\in\Qp[X],
\qquad
\deg\PP,\deg\HH\leq p-1\,.
$$

Moreover, $D_p(0)=1$, so their constant terms are
precisely the normalized truncations:
$$
\PP(0)=pS_p,
\qquad
\HH(0)=p^2V_p\,.
$$

Our task is therefore to compare the constant terms
of these two polynomials. We begin by establishing
the coefficientwise integrality and reduction of $\PP$.
As we shall see, this already controls much of the
arithmetic behavior of the companion polynomial $\HH$.

\begin{proposition}\label{prop:denom}
	For either prime class, $\PP\in\Zp[X]$.
	More precisely:
	\begin{enumerate}
		\item If $p=6N+1$, then $\PP(0)$ is a unit and
		\begin{equation}\label{eq:reduction}
			\overline\PP(X)=\overline\PP(0)\overline U_p(X),
			\qquad
			\overline U_p(X)
			=\prod_{s=0}^{3N-1}
			\left(1-\frac{X}{(3s+2)^2}\right).
		\end{equation}
		In particular, $\deg\overline\PP=m=3N$.
		
		\item If $p=6N+5$, then $\PP\in p\Zp[X]$.
	\end{enumerate}
	Here a bar denotes coefficientwise reduction modulo $p$.
\end{proposition}

\begin{proof}
	
	\medskip
	\noindent
	\textit{The exceptional denominator factor.}
	We first determine the Gauss valuation of $D_p(t^2)$.
	
	In the range $0\leq j\leq p-2$,
	there is exactly one index for which $p\mid6j+7$.
	Indeed, if $p=6N+1$, we have
	$$
	6(N-1)+7=p,
	$$
	whereas if $p=6N+5$, we have
	$$
	6(5N+3)+7=5p.
	$$
	Both indices lie in the required range.
	Since $6$ is invertible modulo $p$ and the index
	range has length less than $p$, there cannot be
	another such index.
	
In either case, since $p\geq7$, the unique multiple of $p$
among the integers $6j+7$ has $p$-adic valuation one.
Consequently, for $0\leq j\leq p-2$, we have
$$
v_G\left(1-\frac{4t^2}{(6j+7)^2}\right)
=
\begin{cases}
	-2, & p\mid 6j+7,\\
	0, & p\nmid 6j+7.
\end{cases}
$$
	By multiplicativity of the Gauss valuation,
	it follows that
	$$
	v_G(D_p(t^2))=-2\,.
	$$
	
For $p=6N+1$, the index $j=N-1$ satisfies
$N-1<m=3N$, so the factor of Gauss valuation $-2$
belongs to $L_p$.
For $p=6N+5$, the index $j=5N+3$ satisfies
$5N+3>m=3N+2$, so the corresponding factor belongs
to $U_p$. Consequently,
\begin{equation}\label{eq:gauss-blocks}
	\bigl(v_G(L_p(t^2)),v_G(U_p(t^2))\bigr)
	=
	\begin{cases}
		(-2,0), & p\equiv1\pmod6,\\
		(0,-2), & p\equiv5\pmod6.
	\end{cases}
\end{equation}

	\medskip
	\noindent
	\textit{Cancellation of the lower denominator block.}
	The terminating Dougall evaluation \eqref{eq:hat} gives
	$$
	\widehat F_p(t)
	=\frac{(3/2)_m(5/6)_m}
	{((7-2t)/6)_m((7+2t)/6)_m}\,.
	$$
Pairing the factors in its denominator, we obtain
\begin{equation}\label{eq:lower-denominator}	
	\begin{aligned}
		&((7-2t)/6)_m((7+2t)/6)_m\\
		&\qquad=
		\prod_{j=0}^{m-1}
		\left(\left(j+\frac76\right)^2-\frac{t^2}{9}\right)\\
		&\qquad=
		(7/6)_m^2
		\prod_{j=0}^{m-1}
		\left(1-\frac{4t^2}{(6j+7)^2}\right)\\
		&\qquad=(7/6)_m^2L_p(t^2)\,.
	\end{aligned}
\end{equation}
	
	Thus, upon multiplication by $pD_p(t^2)$,
	the entire lower denominator block cancels.
	Equivalently, we have the exact polynomial identity
	$$
	pD_p(X)\widehat F_p(\sqrt X)
	=B_pU_p(X),
	\qquad
	B_p=\frac{p(3/2)_m(5/6)_m}{(7/6)_m^2}\,.
	$$
	
	By Lemma~\ref{lem:gauss},
	$$
	v_G(F_p(t)-\widehat F_p(t))\geq2\,.
	$$
	Multiplying by $pD_p(t^2)$ gives
	\begin{align*}
		&v_G\bigl(pD_p(t^2)
		(F_p(t)-\widehat F_p(t))\bigr)\\
		&\qquad\geq1-2+2=1\,.
	\end{align*}
	The expression inside the valuation is precisely
	the polynomial
	$$
	\PP(t^2)-B_pU_p(t^2)\,.
	$$
	Substitution of $X=t^2$ does not change the
	nonzero coefficients of a polynomial.
	Hence we obtain the coefficientwise congruence
	\begin{equation}\label{eq:coeff}
		\PP(X)-B_pU_p(X)\in p\Zp[X]\,.
	\end{equation}
	
	We now examine this congruence in the two prime classes.
	
	\medskip
	\noindent
	\textit{The split-prime case.}
	Suppose that $p=6N+1$, so $m=3N$.
	The exceptional index $j=N-1$ belongs to
	the lower block $L_p$.
	
	The product $(3/2)_m$ contains exactly one
	factor divisible by $p$, namely
	$$
	\frac32+(m-1)=\frac p2\,.
	$$
	Similarly, the product $(7/6)_m$ contains
	exactly one such factor, namely
	$$
	\frac76+(N-1)=\frac p6\,.
	$$
	On the other hand, the first nonunit factor in
	$(5/6)_k$ would occur at $j=5N$, because
	$$
	6(5N)+5=5p\,.
	$$
	Since $5N>m-1$, all factors in $(5/6)_m$
	are units. Therefore,
	$$
	v_p((3/2)_m)=1,\qquad
	v_p((5/6)_m)=0,\qquad
	v_p((7/6)_m)=1\,.
	$$
	Consequently,
	$$
	v_p(B_p)=1+1+0-2=0,
	$$
	so $B_p$ is a unit.
	
By \eqref{eq:gauss-blocks}, we have $v_G(U_p(t^2))=0$.
Hence, by the definition of $U_p(X)$,
$$
U_p(X)\in\Zp[X],
\qquad
\deg\overline U_p=m,
\qquad
U_p(0)=1\,.
$$
	It follows from \eqref{eq:coeff} that
	$\PP\in\Zp[X]$ and
	$$
	\overline\PP(X)=\overline B_p\,\overline U_p(X)\,.
	$$
	Evaluating at $X=0$, we obtain
	$$
	\PP(0)\equiv B_p\pmod p\,.
	$$
	In particular, $\PP(0)$ is a unit, and hence
	$$
	\overline\PP(X)
	=\overline\PP(0)\overline U_p(X)\,.
	$$
	
	It remains to express the reduction of the upper block.
	Writing $j=m+s$, where $0\leq s<m$, we have
	\begin{align*}
		\frac{6j+7}{2}
		&=3m+3s+\frac72\\
		&=\frac{3p}{2}+3s+2\\
		&\equiv3s+2\pmod p\,.
	\end{align*}
	Since all the denominator factors in the upper block
	are units, we may reduce each factor modulo $p$.
	Consequently,
	$$
	\overline U_p(X)
	=\prod_{s=0}^{m-1}
	\left(1-\frac{X}{(3s+2)^2}\right).
	$$
	This proves \eqref{eq:reduction}.
	In particular, since $\PP(0)$ is a unit and the
	leading coefficient of $\overline U_p$ is nonzero,
	we have $\deg\overline\PP=m$.
	
	\medskip
	\noindent
	\textit{The inert-prime case.}
	Suppose that $p=6N+5$, so $m=3N+2$.
	The exceptional denominator index is now $j=5N+3$,
	which belongs to the upper block $U_p$.
	
	As before, the product $(3/2)_m$ contains exactly one
	factor divisible by $p$, namely
	$$
	\frac32+(m-1)=\frac p2\,.
	$$
Unlike in the split case, however, the product
	$(5/6)_m$ also contains exactly one such factor,
	namely
	$$
	\frac56+N=\frac p6\,.
	$$
All factors in $(7/6)_m$ are $p$-adic units, since its first exceptional index $5N+3$ is greater than $m-1$. Thus
\begin{equation}\label{eq:inert-valuations}
	v_p((3/2)_m)=1,
	\qquad
	v_p((5/6)_m)=1,
	\qquad
	v_p((7/6)_m)=0\,.
\end{equation}
	and consequently
	$$
	v_p(B_p)=1+1+1=3\,.
	$$
By \eqref{eq:gauss-blocks}, we have
$$
v_G(U_p(t^2))=-2\,.
$$
	It follows that
	$$
	v_G(B_pU_p(t^2))=3-2=1\,,
	$$
	or equivalently,
	$$
	B_pU_p(X)\in p\Zp[X]\,.
	$$
	Combining this with the common coefficientwise
	congruence \eqref{eq:coeff}, we conclude that
	$$
	\PP(X)\in p\Zp[X]\,.
	$$
	This completes the proof.
\end{proof}

\subsection{A common companion-integrality lemma}
\label{sec:interpolation}

We now use the exact terminating evaluations to transfer
the coefficientwise integrality of $\PP$ to its companion
polynomial $\HH$.

Recall that $x_n=d_n^2$, where $d_n=3n+1$.
By Lemma~\ref{lem:nodal}, we have the exact relation
$$
F_p(d_n)=d_nG_p(d_n)\,.
$$
Multiplying both sides by $pD_p(x_n)$ and using
the definitions of $\PP$ and $\HH$ in \eqref{eq:polys}, we obtain
\begin{equation}\label{eq:nodal}	
		\HH(x_n)=\frac{p}{d_n}\PP(x_n)	
	\qquad(0\leq n<p).
\end{equation}
Since $\deg\HH\leq p-1$, these $p$ nodal values
determine $\HH$ uniquely by Lagrange interpolation.
To establish the $p$-adic integrality of its coefficients,
we examine the valuations of the interpolation denominators.
As we shall see, the factor $p/d_n$ in \eqref{eq:nodal} precisely
compensates for the $p$-adic valuation of the corresponding
Lagrange denominator.
\begin{lemma}\label{lem:pair}
	The $p$ nodes $x_n$ are distinct over $\mathbb Q$.
	Modulo $p$, zero occurs once and every nonzero
	quadratic residue occurs twice.
	
	Let $i$ denote the unique index for which
	$d_i\equiv0\pmod p$, and write
	$$
	d_i=cp,
	\qquad
	c=
	\begin{cases}
		1,&p\equiv1\pmod6,\\
		2,&p\equiv5\pmod6.
	\end{cases}
	$$
	For each $n$, define the Lagrange denominator
	$$
	\Delta_n=\prod_{\substack{0\leq j<p\\j\ne n}}
	(x_n-x_j)\,.
	$$
	Then
	\begin{equation}\label{eq:denv}
		v_p(\Delta_n)=
		\begin{cases}
			0,&n=i,\\
			1,&n\ne i.
		\end{cases}
	\end{equation}
\end{lemma}

\begin{proof}
	The integers $d_n=3n+1$ are positive and distinct
	for $0\leq n<p$. Hence their squares
	$x_n=d_n^2$ are also distinct over $\mathbb Q$.
	
	Since $3$ is invertible modulo $p$, the map
	$$
	n\longmapsto d_n=3n+1
	$$
	is a bijection modulo $p$. In particular, there
	is exactly one index $i$ for which $d_i\equiv0\pmod p$.
	For each nonzero quadratic residue $u\in\Fp$,
	the equation
	$$
	d_n^2\equiv u\pmod p
	$$
	has exactly two solutions, corresponding to the
	two opposite square roots of $u$ in $\Fp$.
	
	We first determine the central index $i$ explicitly.
	If $p=6N+1$, then
	$$
	i=2N,\qquad d_i=3(2N)+1=p\,.
	$$
	If $p=6N+5$, then
	$$
	i=4N+3,\qquad d_i=3(4N+3)+1=2p\,.
	$$
	Both indices lie in the range $0\leq i<p$.
	This proves the asserted formula for $d_i$.
	
	We now determine the valuation of $\Delta_n$.
	At the central node, we have $x_i\equiv0\pmod p$,
	whereas every other node is nonzero modulo $p$.
	Thus
	$$
	x_i-x_j\not\equiv0\pmod p
	\qquad(j\ne i),
	$$
	and all factors of $\Delta_i$ are units.
	Consequently,
	$$
	v_p(\Delta_i)=0\,.
	$$
	
	Next suppose that $n\ne i$.
	There is exactly one other index $j\ne n$ for which
	$$
	x_j\equiv x_n\pmod p\,.
	$$
	For this index, we necessarily have
	$$
	d_j\equiv-d_n\pmod p\,.
	$$
	Since $d_n$ is a unit and $p$ is odd,
	$$
	d_n-d_j\equiv2d_n\not\equiv0\pmod p\,.
	$$
	On the other hand, $p\mid d_n+d_j$.
	The bounds $1\leq d_n,d_j\leq3p-2$ imply
	$$
	0<d_n+d_j\leq6p-4<p^2\,,
	$$
	where the last inequality follows from $p\geq7$.
	Thus $d_n+d_j$ is divisible by $p$ but not by $p^2$,
	so
	$$
	v_p(d_n+d_j)=1\,.
	$$
	Using the factorization
	$$
	x_n-x_j=d_n^2-d_j^2
	=(d_n-d_j)(d_n+d_j),
	$$
	we conclude that
	$$
	v_p(x_n-x_j)=0+1=1\,.
	$$
	
	Every other factor of $\Delta_n$ is a unit,
	since the corresponding node belongs to a
	different residue class modulo $p$.
	Therefore $v_p(\Delta_n)=1$, proving
	\eqref{eq:denv}.
\end{proof}

The preceding lemma identifies a useful compensation
between the terminating parameters and the
Lagrange denominators. Indeed, at the central node
we have $v_p(d_i)=1$ and $v_p(\Delta_i)=0$,
whereas at every noncentral node we have
$v_p(d_n)=0$ and $v_p(\Delta_n)=1$.
Therefore,
\begin{equation}\label{eq:valuation-compensation}
	v_p(d_n\Delta_n)=1
	\qquad(0\leq n<p).
\end{equation}
In particular, every scalar
$$
\frac{p}{d_n\Delta_n}
$$
is a $p$-adic unit.
This is the key observation that allows us
to transfer the coefficientwise integrality
from $\PP$ to $\HH$.

\begin{proposition}[Companion integrality]
	\label{prop:companion}
	If $\PP\in p^r\Zp[X]$ for some integer $r\geq0$,
	then
	$$
	\HH\in p^r\Zp[X]\,.
	$$
	Moreover, the central node satisfies the exact identity
	\begin{equation}\label{eq:central}
		c\HH(c^2p^2)=\PP(c^2p^2),
		\qquad
		c=
		\begin{cases}
			1,&p\equiv1\pmod6,\\
			2,&p\equiv5\pmod6.
		\end{cases}
	\end{equation}
\end{proposition}

\begin{proof}
	Since $\deg\HH\leq p-1$ and the $p$ nodes are
	distinct over $\mathbb Q$, Lagrange interpolation
	over $\Qp$ gives
	\begin{equation}\label{eq:lagrange}
		\HH(X)=\sum_{n=0}^{p-1}
		\frac{\HH(x_n)}{\Delta_n}
		\prod_{\substack{0\leq j<p\\j\ne n}}
		(X-x_j)\,.
	\end{equation}
	Substituting the exact nodal relation
	\eqref{eq:nodal} into this expression, we obtain
	$$
	\HH(X)=\sum_{n=0}^{p-1}
	\frac{p}{d_n\Delta_n}\PP(x_n)
	\prod_{\substack{0\leq j<p\\j\ne n}}
	(X-x_j)\,.
	$$
	
	By \eqref{eq:valuation-compensation},
	every scalar $p/(d_n\Delta_n)$ is a unit.
	Moreover, since $\PP\in p^r\Zp[X]$ and
	$x_n\in\Zp$, we have
	$$
	\PP(x_n)\in p^r\Zp
	\qquad(0\leq n<p).
	$$
	Finally, each polynomial
	$$
	\prod_{\substack{0\leq j<p\\j\ne n}}
	(X-x_j)
	$$
	belongs to $\Zp[X]$.
	
	Consequently, every summand in the Lagrange
	interpolation formula belongs to $p^r\Zp[X]$,
	and therefore
	$$
	\HH\in p^r\Zp[X]\,.
	$$
	
	To establish the remaining assertion, specialize
	the exact nodal relation \eqref{eq:nodal} at
	the central index $i$. Since $d_i=cp$ and
	$x_i=c^2p^2$, we obtain
	$$
	\HH(c^2p^2)
	=\frac{p}{cp}\PP(c^2p^2)
	=\frac1c\PP(c^2p^2)\,.
	$$
	Multiplication by $c$ proves \eqref{eq:central}.
\end{proof}

Combining Propositions~\ref{prop:denom}
and \ref{prop:companion}, we conclude that
$$
\begin{cases}
	\PP,\HH\in\Zp[X],
	& p\equiv1\pmod6,\\[4pt]
	\PP,\HH\in p\Zp[X],
	& p\equiv5\pmod6.
\end{cases}
$$
Thus the additional coefficientwise factor of $p$
in the inert case is automatically transferred
from the first polynomial to its companion.

\subsection{The inert-prime case}\label{sec:inert}

Let $p=6N+5\geq11$ and $m=3N+2$.
In this case, Propositions~\ref{prop:denom}
and \ref{prop:companion} show that both
$\PP$ and $\HH$ are divisible by $p$
coefficientwise.

We shall see that this additional factor of $p$
allows us to transfer the exact relation at the
central interpolation node to the origin
modulo $p^3$. It therefore suffices to establish
the vanishing of the ${}_5F_4$ truncation
$S_p$ modulo $p^2$.

\begin{lemma}\label{lem:inertS}
	For inert primes $p=6N+5\geq11$,
	$$
	S_p\equiv0\pmod{p^2}\,.
	$$
\end{lemma}

\begin{proof}
	Recall that
	$$
	b_k=\frac{(1/2)_k(1/3)_k}{k!(7/6)_k},
	\qquad
	s_k=(4k+1)b_k^2\,.
	$$
	Since $k<p$, the factorial $k!$ is a unit.
	We therefore need only examine the three
	rising factorials occurring in $b_k$.
	
	The unique nonunit factors in these rising factorials
	are determined by the equations
	\begin{align*}
		2j+1=p
		&\quad\Longleftrightarrow\quad j=3N+2=m,\\
		3j+1=2p
		&\quad\Longleftrightarrow\quad j=4N+3,\\
		6j+7=5p
		&\quad\Longleftrightarrow\quad j=5N+3.
	\end{align*}
	Each of the corresponding factors has valuation one.
	Consequently, the first nonunit factors in
	$(1/2)_k$, $(1/3)_k$, and $(7/6)_k$ occur
	respectively when
	$$
	k=m+1=3N+3,\qquad
	k=4N+4,\qquad
	k=5N+4\,.
	$$
	
	In particular, for $0\leq k\leq m$, all three
	rising factorials consist entirely of units, so
	$b_k$ is a unit.
	
	For $m<k<5N+4$, the numerator contains at least
	one nonunit factor, whereas the denominator contains
	none. For $5N+4\leq k<p$, both numerator rising
	factorials contain a nonunit factor, whereas
	$(7/6)_k$ contains exactly one.
	Hence, in either range,
	$$
	v_p(b_k)\geq1
	\qquad(m<k<p).
	$$
	It follows that
	$$
	v_p(s_k)=v_p(4k+1)+2v_p(b_k)\geq2
	\qquad(m<k<p).
	$$
	Thus the upper tail vanishes modulo $p^2$, giving
	$$
	S_p\equiv\sum_{k=0}^m s_k\pmod{p^2}\,.
	$$

We now compare the lower sum with the terminating
Dougall evaluation $\widehat F_p(0)$.
By \eqref{eq:gauss-lower} in the proof of
Lemma~\ref{lem:gauss}, we have
$$
v_G\left(\sum_{k=0}^m w_k(t)
-\widehat F_p(t)\right)\geq 2\,.
$$
To specialize this congruence at $t=0$, we first
clear the denominators. By \eqref{eq:w},
\eqref{eq:hat}, and \eqref{eq:lower-denominator},
we have
$$
L_p(t^2)\left(\sum_{k=0}^m w_k(t)
-\widehat F_p(t)\right)\in\Qp[t]\,.
$$
Moreover, since $p\equiv5\pmod6$, it follows from
\eqref{eq:gauss-blocks} that $v_G(L_p(t^2))=0$.
By the multiplicativity of the Gauss valuation,
$$
v_G\left(
L_p(t^2)\left(\sum_{k=0}^m w_k(t)
-\widehat F_p(t)\right)
\right)\geq 2\,.
$$
Thus every coefficient of this polynomial is divisible
by $p^2$, or equivalently,
$$
L_p(t^2)\left(\sum_{k=0}^m w_k(t)
-\widehat F_p(t)\right)\in p^2\Zp[t]\,.
$$
Evaluating at $t=0$ and using $L_p(0)=1$ and
$w_k(0)=s_k$, we obtain
$$
\sum_{k=0}^m s_k
\equiv\widehat F_p(0)\pmod{p^2}\,.
$$
	
	Combining the last two congruences with the
	terminating evaluation \eqref{eq:hat}, we obtain
	$$
	S_p\equiv\widehat F_p(0)
	=\frac{(3/2)_m(5/6)_m}{(7/6)_m^2}
	\pmod{p^2}\,.
	$$
	
Recall from \eqref{eq:inert-valuations} in the proof of
Proposition~\ref{prop:denom} that, in the inert-prime case,
$$
v_p((3/2)_m)=1,
\qquad
v_p((5/6)_m)=1,
\qquad
v_p((7/6)_m)=0\,.
$$
Consequently,
$$
v_p(\widehat F_p(0))=1+1-2\cdot0=2\,.
$$
It follows that $S_p\equiv0\pmod{p^2}$, as desired.
\end{proof}

\begin{theorem}\label{thm:inert}
	For inert primes $p=6N+5\geq11$,
	$$
	2p^2V_p\equiv pS_p\pmod{p^3},
	\qquad
	p^2V_p\equiv0\pmod{p^3}\,.
	$$
\end{theorem}

\begin{proof}
	By Proposition~\ref{prop:denom}, we have
	$\PP\in p\Zp[X]$. Applying
	Proposition~\ref{prop:companion} with $r=1$,
	we obtain
	$$
	\HH\in p\Zp[X]\,.
	$$
	
	In the inert-prime case, the central parameter
	is $d_i=2p$, so the corresponding interpolation
	node is
	$$
	x_i=d_i^2=4p^2\,.
	$$
	The exact central identity \eqref{eq:central}
	therefore becomes
	$$
	2\HH(4p^2)=\PP(4p^2)\,.
	$$
	
	The important point is that both polynomials
	have all their coefficients divisible by $p$.
	Indeed, for any polynomial
	$$
	J(X)=\sum_{j=0}^{d}c_jX^j\in p\Zp[X],
	$$
	we have
	$$
	J(4p^2)-J(0)
	=\sum_{j=1}^{d}c_j(4p^2)^j\,.
	$$
	Since $v_p(c_j)\geq1$ and
	$v_p((4p^2)^j)=2j$, every term in the last sum
	has valuation at least
	$$
	1+2j\geq3\,.
	$$
	Consequently,
	$$
	J(4p^2)\equiv J(0)\pmod{p^3}\,.
	$$
	
	Applying this observation to $\PP$ and $\HH$,
	we obtain
	$$
	\PP(4p^2)\equiv\PP(0)\pmod{p^3},
	\qquad
	\HH(4p^2)\equiv\HH(0)\pmod{p^3}\,.
	$$
	The exact central identity therefore gives
	$$
	2\HH(0)\equiv\PP(0)\pmod{p^3}\,.
	$$
	By the definitions in \eqref{eq:polys},
	this is precisely
	$$
	2p^2V_p\equiv pS_p\pmod{p^3}\,.
	$$
	
	Finally, Lemma~\ref{lem:inertS} implies that
	$pS_p\equiv0\pmod{p^3}$. Since $2$ is a unit,
	we conclude that
	$$
	p^2V_p\equiv0\pmod{p^3}\,.
	$$
\end{proof}

We have therefore established
$$
p^2V_p\equiv pS_p\equiv0\pmod{p^3}
$$
for all inert primes under consideration.
Since $a_p(g)=0$ in this case by
Proposition~\ref{prop:CM-coefficients},
this completes the proof of Theorem~\ref{thm:main}
for inert primes.

The key observation in the inert case is that both
$\PP(X)$ and $\HH(X)$ belong to $p\Zp[X]$.
Since the central node is $4p^2$, the values of
both polynomials at this node are congruent to
their respective constant terms modulo $p^3$.
This allows us to transfer the exact terminating
identity at the central node to the origin.
\subsection{The split-prime case}
\label{sec:split}
Let $p=6N+1$, $m=3N$, and let $\QR$ denote the set of nonzero quadratic
residues in $\Fp$. There are $m$ such residues, all satisfying $u^m=1$.
Thus $X^m-1=\prod_{u\in\QR}(X-u)$.

\begin{theorem}\label{thm:poly}
For split primes,
\begin{equation}\label{eq:identity}
 \overline\HH(X)=(1-X^m)\overline\PP(X)\,.
\end{equation}
\end{theorem}
\begin{proof}
Propositions~\ref{prop:denom} and \ref{prop:companion} show that both
polynomials are integral. For every nonzero square $u$, choose a node
$x_n\equiv u\pmod p$. Its parameter $d_n$ is a unit and
\eqref{eq:nodal} gives $\HH(x_n)\in p\Zp$.
Hence $\overline\HH(u)=0$. The distinct roots of $X^m-1$ imply
\begin{equation}\label{eq:H-factorization}
	\overline\HH(X)=(1-X^m)Q(X),
	\qquad Q\in\Fp[X],\quad \deg Q\le m\,.
\end{equation}
because $\deg\HH\le2m$. The problem is now to show that
$Q=\overline\PP$.

Fix $u\in\QR$, and let $a=d_n$, $b=d_{n^*}$ be the two distinct nodal
parameters whose squares reduce to $u$. Then $b\equiv-a\pmod p$.
Since $a+b$ is a positive multiple of $p$ satisfying
$a+b\equiv2\pmod3$ and $a+b<6p$, and since
$p\equiv1\pmod3$, we have
$$
a+b=cp,\qquad c\in\{2,5\}\,.
$$
We first record an elementary observation.
For any polynomial $J(X)=\sum_\ell c_\ell X^\ell\in\Zp[X]$
and any distinct $x,y\in\Zp$ satisfying
$x\equiv y\equiv u\pmod p$, we have
\begin{equation}\label{eq:dd}
	\frac{J(x)-J(y)}{x-y}
	=\sum_{\ell\ge1}c_\ell\sum_{j=0}^{\ell-1}x^{\ell-1-j}y^j
	\equiv\overline J'(u)\pmod p\,.
\end{equation}
Use \eqref{eq:nodal} and cancel the common factor $p$ to get
\begin{align}
 \frac{\HH(a^2)-\HH(b^2)}{a^2-b^2}
 &=\frac{p\PP(a^2)/a-p\PP(b^2)/b}{(a-b)(a+b)}\notag\\
 &=\frac{\PP(a^2)/a-\PP(b^2)/b}{c(a-b)}\notag\\
 &\equiv\frac{\overline\PP(u)}{c}\,
 \frac{a^{-1}-b^{-1}}{a-b}
 =-\frac{\overline\PP(u)}{cab}
 \equiv\frac{\overline\PP(u)}{cu}\pmod p.
 \label{eq:slope}
\end{align}
After canceling $p$, every denominator is a unit:
$a,b,a-b$ are units since $u\ne0$ and $b\equiv-a$,
and $c=2$ or $5$ is a unit because $p\ge7$.
We have also used $ab\equiv-a^2=-u\pmod p$.
Combining \eqref{eq:dd} and \eqref{eq:slope} yields
$$
 \overline\HH'(u)=\frac{\overline\PP(u)}{cu}\,.
$$

If $c=2$, we immediately obtain
$$
\overline\HH'(u)=\frac{\overline\PP(u)}{2u}\,.
$$
We shall show that the same identity holds when $c=5$.
If $c=5$, then $d_n+d_{n^*}=5p$ implies
$n+n^*=10N+1$ (since $d_n+d_{n^*}=3(n+n^*)+2$).
Both indices are at most $6N$, so each is at least $4N+1$.
Write $n=4N+1+s$, with $0\le s\le2N-1$.
Then
$$
 d_n-2p=3s+2\,,\qquad u\equiv(3s+2)^2\pmod p.
$$
The product in \eqref{eq:reduction} contains the corresponding factor
$1-X/(3s+2)^2$, since $s<3N$. Hence $\overline\PP(u)=0$.
Thus in both cases we obtain the same formula
\begin{equation}\label{eq:derivative}
 \overline\HH'(u)=\frac{\overline\PP(u)}{2u}
 \qquad(u\in\QR).
\end{equation}

On the other hand, differentiating $\overline\HH=(1-X^m)Q$
at $u\in\QR$ gives
$$
 \overline\HH'(u)=-mu^{m-1}Q(u)=\frac{Q(u)}{2u},
$$
since $u^m=1$ and $-m\equiv1/2\pmod p$.
Consequently $Q(u)=\overline\PP(u)$ for every $u\in\QR$.

At the central node, \eqref{eq:central} with $c=1$ gives
$$
\HH(p^2)=\PP(p^2)\,.
$$
Since both polynomials belong to $\Zp[X]$ and
$p^2\equiv0\pmod p$, reducing this equality modulo $p$ gives
$$
\overline\HH(0)=\overline\PP(0)\,.
$$
Evaluating \eqref{eq:H-factorization} at $X=0$, we obtain
$$
Q(0)=\overline\HH(0)=\overline\PP(0)\,.
$$
Thus $Q$ and $\overline\PP$ agree at every point of
$\QR\cup\{0\}$. Both polynomials have degree at most $m$,
the latter by Proposition~\ref{prop:denom}.
Since they agree at $m+1$ distinct points, they are identical.
This proves \eqref{eq:identity}.
\end{proof}

\begin{corollary}\label{cor:split}
For split primes, $p^2V_p\equiv pS_p\pmod{p^3}$.
\end{corollary}
\begin{proof}
Put $E(X)=\HH(X)-\PP(X)\in\Zp[X]$.
Theorem~\ref{thm:poly} gives
$\overline E(X)=-X^m\overline\PP(X)$, so the linear coefficient of
$E$ belongs to $p\Zp$ (as $m=3N\ge3$).
At the central node $E(p^2)=0$ exactly. Writing
$E(X)=\sum_{j=0}^{2m}e_jX^j$, we have
$$
 0=E(p^2)=E(0)+p^2E'(0)+\sum_{j=2}^{2m}e_jp^{2j}\,.
$$
The linear term is in $p^3\Zp$ and the last sum is in $p^4\Zp$,
so $E(0)=p^2V_p-pS_p\in p^3\Zp$.
\end{proof}
Combining Theorem~\ref{thm:inert} and
Corollary~\ref{cor:split}, we obtain
$$
p^2V_p\equiv pS_p\pmod{p^3}
$$
for all primes $p\ge7$.
It remains to evaluate $pS_p$ modulo $p^3$ for split primes.

\section{Evaluation at split primes by symmetric gamma quotients}
\label{sec:fivefour-strong}
By Corollary~\ref{cor:split}, it remains to
evaluate the normalized ${}_5F_4$ truncation $pS_p$
modulo $p^3$ for split primes.
In view of Proposition~\ref{prop:cm-unit-root},
it suffices to establish the congruence
$$
pS_p\equiv j_p^3\pmod{p^3}\,.
$$
Our strategy is to transfer the original truncation
to the central terminating parameter $t=p$, where
Dougall's summation gives an exact product of rising
factorials. We shall then evaluate this product,
together with the denominator correction, by means
of Morita's $p$-adic gamma function.
\subsection{Transfer to the central terminating value}

Throughout this section let $p=6N+1$, so $m=3N$.
In the split-prime case, the central terminating
parameter is $d_{2N}=p$, and the corresponding
interpolation node is $x_{2N}=p^2$.
By Lemma~\ref{lem:nodal}, the terminating value
at this parameter is
\begin{equation}\label{eq:A}
F_p(p)=A_{2N}
	=\frac{(3/2)_{2N}(2/3)_{2N}}
	{(2N)!(1/6)_{2N}}\,.
\end{equation}

Recall that Proposition~\ref{prop:denom} gives
the coefficientwise congruence
$$
\PP(X)\equiv\PP(0)U_p(X)\pmod p\,.
$$
Consider the difference polynomial
$$
E_p(X)=\PP(X)-\PP(0)U_p(X)\,.
$$
The preceding congruence shows that
$E_p\in p\Zp[X]$. Moreover, since $U_p(0)=1$,
we have
$$
E_p(0)=\PP(0)-\PP(0)U_p(0)=0\,.
$$
Consequently,
$$
E_p(X)\in pX\Zp[X]\,.
$$

Evaluating at the central node $X=p^2$ introduces
an additional factor of $p^2$, and hence
$$
E_p(p^2)\in p^3\Zp\,.
$$
%
Equivalently,
\begin{equation}\label{eq:transfer-polynomial}
	\PP(p^2)\equiv\PP(0)U_p(p^2)
	\pmod{p^3}\,.
\end{equation}

Recall from \eqref{eq:FG} and \eqref{eq:w} that
$F_p(0)=S_p$. By the definition of $\PP$ in
\eqref{eq:polys} and the fact that $D_p(0)=1$, we have
\begin{equation}\label{eq:transfer-origin}
	\PP(0)=pD_p(0)F_p(0)=pS_p\,.
\end{equation}
On the other hand, using
$D_p(X)=L_p(X)U_p(X)$ and the exact terminating
evaluation \eqref{eq:A}, we obtain
\begin{equation}\label{eq:transfer-central}
	\begin{aligned}
		\PP(p^2)
		&=pD_p(p^2)F_p(p)\\
		&=pA_{2N}L_p(p^2)U_p(p^2)\,.
	\end{aligned}
\end{equation}
Substituting \eqref{eq:transfer-origin} and
\eqref{eq:transfer-central} into
\eqref{eq:transfer-polynomial}, we obtain
\begin{equation}\label{eq:transfer-before-cancel}
	pA_{2N}L_p(p^2)U_p(p^2)
	\equiv pS_pU_p(p^2)\pmod{p^3}\,.
\end{equation}
To cancel the common factor $U_p(p^2)$, we first
show that it is a $p$-adic unit.
Recall that the upper denominator block is defined by
$$
U_p(X)=\prod_{j=m}^{p-2}
\left(1-\frac{4X}{(6j+7)^2}\right)\,.
$$
In the split-prime case, $j=N-1$ is the unique index
in the range $0\leq j\leq p-2$ for which $p\mid6j+7$.
Since $N-1<m=3N$, all the denominators in the
above product are $p$-adic units. Thus
$$
U_p(p^2)
=\prod_{j=m}^{p-2}
\left(1-\frac{4p^2}{(6j+7)^2}\right)
\equiv1\pmod{p^2}\,.
$$
In particular, $U_p(p^2)$ is a $p$-adic unit.
Cancelling this common factor in
\eqref{eq:transfer-before-cancel}, we obtain
\begin{equation}\label{eq:transfer}
	pS_p\equiv pA_{2N}L_p(p^2)\pmod{p^3}\,.
\end{equation}
This completes the transfer from the original
truncated sum to an exact terminating Dougall value
multiplied by the lower denominator block. It remains to evaluate
$pA_{2N}L_p(p^2)$ modulo $p^3$.

\subsection{Evaluation using symmetric gamma quotients}

We shall evaluate the product $pA_{2N}L_p(p^2)$
using symmetric quotients of Morita's $p$-adic gamma
function. These quotients arise naturally from the
factors in $L_p(p^2)$ and also account for the shifted
gamma factors arising from $A_{2N}$.
The evaluation relies on the recurrence, reflection,
and continuity properties of $\Gamma_p$.

\subsubsection*{Conversion of the terminating Dougall value}

We begin by expressing the terminating Dougall value
$A_{2N}$ in terms of the $p$-adic gamma function
introduced by Morita~\cite{Morita1975},
$$
\Gamma_p:\Zp\longrightarrow\Zp^\times\,.
$$
Recall its recurrence and reflection formulas
\begin{align*}
	\frac{\Gamma_p(x+1)}{\Gamma_p(x)}
	&=
	\begin{cases}
		-x,&x\in\Zp^\times,\\
		-1,&x\in p\Zp,
	\end{cases}\\
	\Gamma_p(x)\Gamma_p(1-x)
	&=(-1)^{a_0(x)}\,,
\end{align*}
where $a_0(x)\in\{1,\ldots,p\}$ is the least
positive representative of $x$ modulo $p$.

The recurrence shows that the gamma function
records the unit factors in a rising factorial,
while omitting its nonunit factors.
More precisely, for $n\geq0$, iteration gives
$$
\frac{\Gamma_p(x+n)}{\Gamma_p(x)}
=(-1)^n
\prod_{\substack{0\leq j<n\\x+j\in\Zp^\times}}
(x+j)\,.
$$
Restoring the omitted factors divisible by $p$, we obtain
\begin{equation}\label{eq:pochhammer-gamma}
	(x)_n=(-1)^n
	\frac{\Gamma_p(x+n)}{\Gamma_p(x)}
	\prod_{\substack{0\leq j<n\\x+j\in p\Zp}}
	(x+j)\,.
\end{equation}

Put
$$
\delta=\frac p3,\qquad
2N=\delta-\frac13\,.
$$
We apply \eqref{eq:pochhammer-gamma} to the four
rising factorials in
$$
A_{2N}=\frac{(3/2)_{2N}(2/3)_{2N}}
{(1)_{2N}(1/6)_{2N}}\,.
$$
Since $2N$ is even, the sign $(-1)^{2N}$
equals one in each case.

%
%
\paragraph{The factor $(3/2)_{2N}$.}
For $0\leq j<2N$, the factors $(2j+3)/2$
are $p$-adic units, since $3\leq 2j+3\leq 4N+1<p$.
Since
$$
\frac32+2N=\frac76+\delta,
$$
it follows from \eqref{eq:pochhammer-gamma} that
$$
(3/2)_{2N}
=\frac{\Gamma_p(7/6+\delta)}{\Gamma_p(3/2)}\,.
$$

\paragraph{The factor $(2/3)_{2N}$.}
For $0\leq j<2N$, the factors $(3j+2)/3$
are $p$-adic units, since $2\leq 3j+2\leq 6N-1=p-2$.
Since
$$
\frac23+2N=\frac13+\delta,
$$
it follows from \eqref{eq:pochhammer-gamma} that
$$
(2/3)_{2N}
=\frac{\Gamma_p(1/3+\delta)}{\Gamma_p(2/3)}\,.
$$

\paragraph{The factorial $(2N)!$.}
All factors of $(1)_{2N}=(2N)!$
are $p$-adic units because $2N<p$.
Since
$$
1+2N=\frac23+\delta,
$$
it follows from \eqref{eq:pochhammer-gamma} that
$$
(2N)!
=\frac{\Gamma_p(2/3+\delta)}{\Gamma_p(1)}\,.
$$

\paragraph{The factor $(1/6)_{2N}$.}
Since $6N+1=p$, the congruence
$$
6j+1\equiv0\pmod p
$$
has the unique solution $j=N$ in the range
$0\leq j<2N$. Thus exactly one factor of
$(1/6)_{2N}$ is divisible by $p$, namely
$$
N+\frac16=\frac p6\,.
$$
Since
$$
\frac16+2N=-\frac16+\delta,
$$
it follows from \eqref{eq:pochhammer-gamma} that
$$
(1/6)_{2N}
=\frac p6
\frac{\Gamma_p(-1/6+\delta)}{\Gamma_p(1/6)}\,.
$$

Substituting the four gamma evaluations into
the expression for $A_{2N}$, we obtain
$$
A_{2N}=\frac6p
\frac{
	\Gamma_p(7/6+\delta)\Gamma_p(1/3+\delta)
	\Gamma_p(1)\Gamma_p(1/6)
}{
	\Gamma_p(3/2)\Gamma_p(2/3)
	\Gamma_p(2/3+\delta)\Gamma_p(-1/6+\delta)
}\,.
$$
In particular, $pA_{2N}$ is a $p$-adic unit.

Recall that the factor of $L_p(p^2)$ corresponding
to $j=N-1$ is
$$
1-\frac{4p^2}{(6(N-1)+7)^2}
=1-\frac{4p^2}{p^2}
=-3\,.
$$
To incorporate this factor into the gamma quotient,
we multiply the preceding expression for $A_{2N}$
by $-3p$ and obtain
\begin{equation}\label{eq:shifted}
	-3pA_{2N}=-18
	\frac{
		\Gamma_p(7/6+\delta)\Gamma_p(1/3+\delta)
		\Gamma_p(1)\Gamma_p(1/6)
	}{
		\Gamma_p(3/2)\Gamma_p(2/3)
		\Gamma_p(2/3+\delta)\Gamma_p(-1/6+\delta)
	}\,.
\end{equation}

The dependence on the terminating index $2N$
in \eqref{eq:shifted} is now expressed through
the shifts by $\delta=p/3$.
Setting $\delta=0$ in the gamma quotient on the
right-hand side, we define
\begin{equation}\label{eq:C}
	C_p=-18
	\frac{
		\Gamma_p(7/6)\Gamma_p(1/3)
		\Gamma_p(1)\Gamma_p(1/6)
	}{
		\Gamma_p(3/2)\Gamma_p(2/3)^2
		\Gamma_p(-1/6)
	}\,.
\end{equation}
Since all gamma values are $p$-adic units
and $p\geq7$, we have $C_p\in\Zp^\times$.

We shall show that the denominator correction
$L_p(p^2)$ compensates for the shifts in
\eqref{eq:shifted}, yielding
$$
pA_{2N}L_p(p^2)\equiv C_p\pmod{p^3}\,.
$$
We shall then identify $C_p$ with the CM unit root
in Section~\ref{subsec:unshifted-gamma}.
\subsubsection*{Motivation and properties of the symmetric gamma quotient}

The lower denominator block has the product
representation
\begin{equation}\label{eq:L-product}
	L_p(p^2)
	=\prod_{j=0}^{m-1}
	\left(1-\frac{4p^2}{(6j+7)^2}\right)
	=\prod_{j=0}^{m-1}
	\left(1-\frac{\delta^2}{(j+7/6)^2}\right)\,.
\end{equation}

For a unit $x$, the elementary factorization
$$
1-\frac{\delta^2}{x^2}
=\frac{(x+\delta)(x-\delta)}{x^2}
$$
suggests expressing each factor as a quotient
of consecutive gamma values.
Indeed, the recurrence of $\Gamma_p$ supplies
precisely the linear factors $x+\delta$,
$x-\delta$, and $x$.

We are thus led naturally to the symmetric
gamma quotient
$$
\mathcal G_p(x)
=\frac{\Gamma_p(x+\delta)\Gamma_p(x-\delta)}
{\Gamma_p(x)^2}\,.
$$

The following lemma establishes three properties
of the symmetric gamma quotient that will be used
in the subsequent evaluation.

\begin{lemma}\label{lem:sym}
	For $x\in\Zp$ and $\delta=p/3$, the symmetric
	gamma quotient satisfies
	\begin{align}
		\frac{\mathcal G_p(x+1)}{\mathcal G_p(x)}
		&=
		\begin{cases}
			1-\delta^2/x^2,&x\in\Zp^\times,\\
			1,&x\in p\Zp,
		\end{cases}
		\label{eq:rec}\\
		\mathcal G_p(1-x)
		&=\mathcal G_p(x)^{-1},
		\label{eq:refl}\\
		\mathcal G_p(x+py)
		&\equiv\mathcal G_p(x)\pmod{p^3}
		\qquad(y\in\Zp).
		\label{eq:period}
	\end{align}
\end{lemma}

\begin{proof}
	
	\medskip
	\noindent
	\textit{Recurrence.}
	By definition,
	$$
	\frac{\mathcal G_p(x+1)}{\mathcal G_p(x)}
	=
	\frac{\Gamma_p(x+1+\delta)}{\Gamma_p(x+\delta)}
	\frac{\Gamma_p(x+1-\delta)}{\Gamma_p(x-\delta)}
	\left(\frac{\Gamma_p(x)}{\Gamma_p(x+1)}\right)^2.
	$$
	
	Since $\delta\in p\Zp$, the three arguments
	$x$, $x+\delta$, and $x-\delta$ have the same
	residue modulo $p$.
	
	If $x$ is a unit, all three arguments are units.
	Applying the gamma recurrence to each quotient
	gives
	$$
	\frac{\mathcal G_p(x+1)}{\mathcal G_p(x)}
	=
	\frac{[-(x+\delta)][-(x-\delta)]}{(-x)^2}
	=1-\frac{\delta^2}{x^2}\,.
	$$
	
	If $x$ is a nonunit, all three arguments
	belong to $p\Zp$, so each recurrence factor
	equals $-1$. In this case,
	$$
	\frac{\mathcal G_p(x+1)}{\mathcal G_p(x)}
	=\frac{(-1)^2}{(-1)^2}=1\,.
	$$
	This proves \eqref{eq:rec}.
	
	\medskip
	\noindent
	\textit{Reflection.}
	The symmetry of the shifts $\delta$ and $-\delta$
	allows us to group the factors into complementary
	gamma arguments:
	\begin{align*}
		\mathcal G_p(x)\mathcal G_p(1-x)
		&=
		\frac{\Gamma_p(x+\delta)\Gamma_p(1-x-\delta)}
		{\Gamma_p(x)\Gamma_p(1-x)}\\
		&\quad\times
		\frac{\Gamma_p(x-\delta)\Gamma_p(1-x+\delta)}
		{\Gamma_p(x)\Gamma_p(1-x)}\\
		&=
		\frac{(-1)^{a_0(x+\delta)+a_0(x-\delta)}}
		{(-1)^{2a_0(x)}}\,.
	\end{align*}
	Since $\delta\in p\Zp$, we have
	$$
	a_0(x+\delta)=a_0(x-\delta)=a_0(x).
	$$
	Thus
	$$
	\mathcal G_p(x)\mathcal G_p(1-x)=1\,.
	$$
	All gamma values are units, so
	$\mathcal G_p(x)$ is a unit.
	This proves \eqref{eq:refl}.

\medskip
\noindent
\textit{Periodicity modulo $p^3$.}
We first establish the congruence for a shift by $p$.
Iterating \eqref{eq:rec}, we obtain
\begin{align*}
	\frac{\mathcal G_p(x+p)}{\mathcal G_p(x)}
	&=\prod_{j=0}^{p-1}
	\frac{\mathcal G_p(x+j+1)}{\mathcal G_p(x+j)}\\
	&=\prod_{\substack{0\leq j<p\\x+j\in\Zp^\times}}
	\left(1-\frac{\delta^2}{(x+j)^2}\right)\,.
\end{align*}
Since $\delta\in p\Zp$, expanding the product
modulo $p^3$ gives
$$
\frac{\mathcal G_p(x+p)}{\mathcal G_p(x)}
\equiv
1-\delta^2
\sum_{\substack{0\leq j<p\\x+j\in\Zp^\times}}
\frac{1}{(x+j)^2}
\pmod{p^3}\,.
$$
As $x+j$ runs through a complete system of residues
modulo $p$ and inversion permutes $\Fp^\times$, we have
$$
\sum_{\substack{0\leq j<p\\x+j\in\Zp^\times}}
\frac{1}{(x+j)^2}
\equiv
\sum_{a\in\Fp^\times}a^{-2}
=\sum_{a\in\Fp^\times}a^2
=0\pmod p\,.
$$
Consequently,
$$
\mathcal G_p(x+p)\equiv\mathcal G_p(x)\pmod{p^3}\,.
$$
Iterating this congruence gives
$$
\mathcal G_p(x+np)\equiv\mathcal G_p(x)\pmod{p^3}
$$
for every nonnegative integer $n$.
By continuity of $\mathcal G_p$, the congruence
extends from nonnegative integers to all $y\in\Zp$.
Thus
$$
\mathcal G_p(x+py)\equiv\mathcal G_p(x)\pmod{p^3}
\qquad(y\in\Zp)\,.
$$
This proves \eqref{eq:period}.
\end{proof}
\subsubsection{Cancellation of the two symmetric products}

We now use the symmetric gamma quotient to
evaluate the product $pA_{2N}L_p(p^2)$. We first express the lower denominator block
as a telescoping gamma quotient.
Recall from \eqref{eq:L-product} that
$$
L_p(p^2)
=\prod_{j=0}^{m-1}
\left(1-\frac{\delta^2}{(j+7/6)^2}\right)\,.
$$
In this product, the only nonunit denominator
argument occurs at $j=N-1$, where
$$
j+\frac76=\frac p6\,.
$$
At this index, the corresponding factor equals
$$
1-\frac{(p/3)^2}{(p/6)^2}=-3\,.
$$

For every other index, $j+7/6$ is a unit.
The recurrence \eqref{eq:rec} therefore gives
$$
1-\frac{\delta^2}{(j+7/6)^2}
=
\frac{\mathcal G_p(7/6+j+1)}
{\mathcal G_p(7/6+j)}\,.
$$
At the exceptional index, the recurrence quotient
equals one, rather than $-3$.

Extracting the exceptional factor $-3$
thus allows us to include every index in
the consecutive product. Hence
\begin{align*}
	L_p(p^2)
	&=-3\prod_{j=0}^{m-1}
	\frac{\mathcal G_p(7/6+j+1)}
	{\mathcal G_p(7/6+j)}\\
	&=-3
	\frac{\mathcal G_p(7/6+m)}
	{\mathcal G_p(7/6)}\,.
\end{align*}
We have obtained the exact identity
\begin{equation}\label{eq:Lgamma}
	L_p(p^2)
	=-3\frac{\mathcal G_p(7/6+m)}
	{\mathcal G_p(7/6)}\,.
\end{equation}

We next express the shifted Dougall product
in terms of the same symmetric quotient.
Dividing \eqref{eq:shifted} by \eqref{eq:C}
and cancelling the common gamma factors gives
\begin{equation}\label{eq:shifted-ratio}
	\frac{-3pA_{2N}}{C_p}
	=
	\frac{\Gamma_p(7/6+\delta)\Gamma_p(-1/6)}
	{\Gamma_p(7/6)\Gamma_p(-1/6+\delta)}
	\cdot
	\frac{\Gamma_p(1/3+\delta)\Gamma_p(2/3)}
	{\Gamma_p(1/3)\Gamma_p(2/3+\delta)}\,.
\end{equation}

The reflection formula at $x$
and $x-\delta$ gives
\begin{align*}
	\Gamma_p(x)\Gamma_p(1-x)
	&=(-1)^{a_0(x)},\\
	\Gamma_p(x-\delta)\Gamma_p(1-x+\delta)
	&=(-1)^{a_0(x-\delta)}
	=(-1)^{a_0(x)}\,.
\end{align*}
Equating these two expressions and dividing
by unit factors, we obtain
$$
\frac{\Gamma_p(1-x)}
{\Gamma_p(1-x+\delta)}
=
\frac{\Gamma_p(x-\delta)}
{\Gamma_p(x)}\,.
$$
Consequently,
\begin{equation}\label{eq:symmetric-reflection}
	\frac{\Gamma_p(x+\delta)\Gamma_p(1-x)}
	{\Gamma_p(x)\Gamma_p(1-x+\delta)}
	=
	\frac{\Gamma_p(x+\delta)\Gamma_p(x-\delta)}
	{\Gamma_p(x)^2}
	=\mathcal G_p(x)\,.
\end{equation}

Applying \eqref{eq:symmetric-reflection} with
$x=7/6$ and $x=1/3$ to the first and second
factors in \eqref{eq:shifted-ratio}, respectively,
we obtain
\begin{equation}\label{eq:shifted-symmetric}
	\frac{-3pA_{2N}}{C_p}
	=\mathcal G_p(7/6)\mathcal G_p(1/3)\,.
\end{equation}

Combining \eqref{eq:shifted-symmetric} with
\eqref{eq:Lgamma}, we obtain
\begin{equation}\label{eq:combined-gamma}
	\begin{aligned}
		pA_{2N}L_p(p^2)
		&=(-3pA_{2N})
		\frac{\mathcal G_p(7/6+m)}{\mathcal G_p(7/6)}\\
		&=C_p\mathcal G_p(7/6)\mathcal G_p(1/3)
		\frac{\mathcal G_p(7/6+m)}{\mathcal G_p(7/6)}\\
		&=C_p\mathcal G_p(7/6+m)\mathcal G_p(1/3)\,.
	\end{aligned}
\end{equation}
Since $m=(p-1)/2$, we have
$$
\frac76+m
=\frac76+\frac{p-1}{2}
=\frac23+\frac p2\,.
$$
The periodicity congruence \eqref{eq:period},
applied with $x=2/3$ and $y=1/2$, gives
\begin{equation}\label{eq:gamma-period-special}
	\mathcal G_p(7/6+m)
	\equiv\mathcal G_p(2/3)\pmod{p^3}\,.
\end{equation}
The reflection identity \eqref{eq:refl} yields
\begin{equation}\label{eq:gamma-refl-special}
	\mathcal G_p(2/3)\mathcal G_p(1/3)=1\,.
\end{equation}
Substituting \eqref{eq:gamma-period-special} and
\eqref{eq:gamma-refl-special} into
\eqref{eq:combined-gamma}, we obtain
$$
pA_{2N}L_p(p^2)
\equiv C_p\mathcal G_p(2/3)\mathcal G_p(1/3)
=C_p\pmod{p^3}\,.
$$
By the transfer congruence \eqref{eq:transfer},
we conclude that
\begin{equation}\label{eq:SC}
	pS_p\equiv C_p\pmod{p^3}\,.
\end{equation}
In view of \eqref{eq:SC}, it remains to identify
the unshifted gamma quotient $C_p$ with the CM
unit root $j_p^3$.

\subsection{The unshifted gamma quotient}
\label{subsec:unshifted-gamma}

We shall now show that the unshifted gamma
quotient defined in \eqref{eq:C} satisfies
$$
C_p=
\left(\frac{\Gamma_p(1/3)^2}
{\Gamma_p(2/3)}\right)^3
=j_p^3\,.
$$

We first use the recurrence formulas
$$
\Gamma_p(7/6)=-\frac{\Gamma_p(1/6)}6,
\qquad
\Gamma_p(3/2)=-\frac{\Gamma_p(1/2)}2,
\qquad
\Gamma_p(1)=-1\,.
$$

Since $p=6N+1$, the least positive residues
of $7/6$, $1/3$, and $1/2$ modulo $p$ are
respectively
$$
5N+2,\qquad 4N+1,\qquad 3N+1\,.
$$
The reflection formula therefore gives
\begin{align}
	\Gamma_p(7/6)\Gamma_p(-1/6)
	&=(-1)^N,\\
	\Gamma_p(1/3)\Gamma_p(2/3)
	&=-1,\\
	\Gamma_p(1/2)^2
	&=(-1)^{N+1}\,.\label{eq:refl-one-half}
\end{align}

Substituting the recurrence values into
\eqref{eq:C}, we obtain
$$
C_p=6
\frac{\Gamma_p(1/6)^2\Gamma_p(1/3)}
{\Gamma_p(1/2)\Gamma_p(2/3)^2\Gamma_p(-1/6)}\,.
$$
Using the reflection identity at $7/6$
together with its recurrence, we have
$$
\frac1{\Gamma_p(-1/6)}
=(-1)^N\Gamma_p(7/6)
=\frac{(-1)^{N+1}}6\Gamma_p(1/6)\,.
$$
Consequently,
\begin{equation}\label{eq:C1}
	C_p=(-1)^{N+1}
	\frac{\Gamma_p(1/6)^3\Gamma_p(1/3)}
	{\Gamma_p(1/2)\Gamma_p(2/3)^2}\,.
\end{equation}

To eliminate the gamma value at $1/6$,
we use the duplication formula for Morita's
$p$-adic gamma function
(see Cohen~\cite[Theorem~11.6.14]{Cohen2007II}):
\begin{equation}\label{eq:cohen-dup}
	\frac{\Gamma_p(s)\Gamma_p(s+1/2)}
	{\Gamma_p(2s)\Gamma_p(1/2)}
	=
	\frac{1}{2^{[2s-1-(2s-1)\backslash p]}}\,.
\end{equation}
Here, for $x\in\Zp$, the quotient $x\backslash p$
is defined by
$$
x\backslash p=\frac{x-r}{p},
\qquad
0\leq r<p,\quad r\equiv x\pmod p\,,
$$
and the generalized power
$2^{[x-x\backslash p]}$ is the continuous
extension of $2^{x-\lfloor x/p\rfloor}$
from the nonnegative integers to $\Zp$.

Taking $s=1/6$ in \eqref{eq:cohen-dup},
we need to evaluate
$2^{[-2/3-(-2/3)\backslash p]}$.
Since $p=6N+1$, the nonnegative integers
$$
x_\ell=\frac{2(p^\ell-1)}3
$$
tend to $-2/3$ in $\Zp$ as $\ell\to\infty$.
Writing
$$
x_\ell
=p\frac{2(p^{\ell-1}-1)}3+4N
$$
and noting that $0\leq4N<p$, we obtain
$$
x_\ell\backslash p
=\frac{2(p^{\ell-1}-1)}3\,.
$$
Consequently,
$$
x_\ell-x_\ell\backslash p
=\frac{2(p-1)}3p^{\ell-1}
=4Np^{\ell-1}\,.
$$

Let $\omega$ denote the Teichm\"uller character,
given by
$$
\omega(a)=\lim_{\ell\to\infty}a^{p^\ell},
\qquad a\in\Zp^\times\,.
$$
By the definition of the generalized power,
we have
\begin{equation}\label{eq:cohen-power}
	2^{[-2/3-(-2/3)\backslash p]}
	=\lim_{\ell\to\infty}
	\left(2^{p^{\ell-1}}\right)^{4N}
	=\omega(2)^{4N}\,.
\end{equation}
Substituting \eqref{eq:cohen-power} into
\eqref{eq:cohen-dup} at $s=1/6$ and using
$\omega(2)^{p-1}=1$, we obtain
\begin{equation}\label{eq:dup}
	\frac{\Gamma_p(1/6)\Gamma_p(2/3)}
	{\Gamma_p(1/3)\Gamma_p(1/2)}
	=\omega(2)^{-4N}
	=\omega(2)^{(p-1)/3}\,.
\end{equation}

Cubing \eqref{eq:dup} eliminates the
Teichm\"uller factor, giving
\begin{equation}\label{eq:dup-cubed}
	\Gamma_p(1/6)^3
	=
	\frac{\Gamma_p(1/3)^3\Gamma_p(1/2)^3}
	{\Gamma_p(2/3)^3}\,.
\end{equation}
Substituting \eqref{eq:dup-cubed} into
\eqref{eq:C1} and using the reflection formula
at $1/2$ in \eqref{eq:refl-one-half}, we obtain
\begin{align*}
	C_p
	&=(-1)^{N+1}
	\frac{\Gamma_p(1/3)^4\Gamma_p(1/2)^2}
	{\Gamma_p(2/3)^5}\\
	&=\frac{\Gamma_p(1/3)^4}
	{\Gamma_p(2/3)^5}\,.
\end{align*}
Finally, using the reflection identity
$\Gamma_p(1/3)\Gamma_p(2/3)=-1$, we obtain
\begin{equation}\label{eq:C-j}
	C_p
	=\frac{\Gamma_p(1/3)^6}{\Gamma_p(2/3)^3}
	=\left(\frac{\Gamma_p(1/3)^2}
	{\Gamma_p(2/3)}\right)^3
	=j_p^3\,.
\end{equation}
where $j_p$ is defined in \eqref{eq:jp}.

\subsection{The unit-root congruence}

Combining \eqref{eq:SC} with \eqref{eq:C-j},
we obtain
$$
pS_p\equiv C_p=j_p^3\pmod{p^3}\,.
$$
By Proposition~\ref{prop:cm-unit-root}, we have
the exact identity
$$
a_p(g)=j_p^3+\frac{p^3}{j_p^3}\,.
$$
Since $j_p\in\Zp^\times$, we have
$p^3/j_p^3\in p^3\Zp$. Hence
$$
pS_p\equiv j_p^3\equiv a_p(g)\pmod{p^3}\,.
$$
The finite comparison in Corollary~\ref{cor:split}
now gives
$$
p^2V_p\equiv pS_p\equiv a_p(g)\pmod{p^3}
$$
for every split prime $p\geq7$.

Together with the inert-prime result in
Theorem~\ref{thm:inert}, this completes the proof
of Theorem~\ref{thm:main}.
\section{Concluding remarks}

The finite comparison and the modular evaluation play
complementary roles. The common deformation of the two
hypergeometric truncations, together with Dougall's
terminating summation formulas, gives an exact relation
at the interpolation nodes. At inert primes, both
denominator-cleared polynomials have coefficients
divisible by $p$. At split primes, polynomial
interpolation over $\mathbb{F}_p$ establishes the
comparison of the normalized truncations.
The evaluation of the normalized $\F{5}{4}$
truncation then identifies their common value modulo
$p^3$ with the $p$-adic unit root of the CM Hecke
polynomial. Thus no separate evaluation of the
$\F{7}{6}$ truncation is needed.

\begin{remark}
	An independent proof of the weaker supercongruence
	$$
	p^2V_p\equiv a_p(g)\pmod{p^2}
	$$
	can be obtained by analyzing the $p$-adic valuations
	of the individual summands and applying harmonic number
	and classical binomial coefficient congruences.
	While that approach reveals the arithmetic structure
	of the individual summands, the global interpolation
	method developed here yields the stronger congruence
	modulo $p^3$ and explains the relationship between
	the two hypergeometric truncations.
\end{remark}

\section*{Acknowledgements}
\paragraph{Use of artificial intelligence.}
The research reported in this article, including computational
exploration, proof strategy, the checking of calculations, and the
preparation and proofreading of the manuscript, was carried out by the
author with the assistance of the AI system ChatGPT (OpenAI).
All mathematical statements, computations, and proofs have been
checked and verified by the author, who takes full responsibility for
the correctness and integrity of the article.
\bibliographystyle{amsplain}
\bibliography{references}

@article{BorweinBorweinGarvan1994,
  author  = {Borwein, Jonathan M. and
             Borwein, Peter B. and
             Garvan, Frank G.},
  title   = {Some Cubic Modular Identities of {R}amanujan},
  journal = {Transactions of the American Mathematical Society},
  volume  = {343},
  number  = {1},
  pages   = {35--47},
  year    = {1994}
}

@book{Cohen2007II,
  author    = {Cohen, Henri},
  title     = {Number Theory. Vol. II: Analytic and Modern Tools},
  series    = {Graduate Texts in Mathematics},
  volume    = {240},
  publisher = {Springer},
  address   = {New York},
  year      = {2007}
}

@article{Long2011,
    AUTHOR = {Long, Ling},
     TITLE = {Hypergeometric evaluation identities
              and supercongruences},
   JOURNAL = {Pacific J. Math.},
    VOLUME = {249},
    NUMBER = {2},
      YEAR = {2011},
     PAGES = {405--418},
}

@article{AGLT2025I,
    AUTHOR = {Allen, Michael and Grove, Brian
              and Long, Ling and Tu, Fang-Ting},
     TITLE = {The explicit hypergeometric-modularity
              method {I}},
   JOURNAL = {Adv. Math.},
    VOLUME = {478},
      YEAR = {2025},
     PAGES = {Paper No. 110411},
       DOI = {10.1016/j.aim.2025.110411},
}

@article{AGLT2025II,
    AUTHOR = {Allen, Michael and Grove, Brian
              and Long, Ling and Tu, Fang-Ting},
     TITLE = {The explicit hypergeometric-modularity
              method {II}},
   JOURNAL = {Res. Math. Sci.},
    VOLUME = {12},
      YEAR = {2025},
     PAGES = {Paper No. 84},
       DOI = {10.1007/s40687-025-00566-y},
}

@misc{GLRT2026III,
    AUTHOR = {Grove, Brian and Long, Ling
              and Rosen, Esme and Tu, Fang-Ting},
     TITLE = {The Explicit Hypergeometric Modularity
              Method {III}},
      YEAR = {2026},
    EPRINT = {2607.25173},
ARCHIVEPREFIX = {arXiv},
PRIMARYCLASS = {math.NT},
      NOTE = {Preprint, arXiv:2607.25173},
       URL = {https://arxiv.org/abs/2607.25173},
}

@incollection{VanHamme1997,
    AUTHOR = {van Hamme, Lucien},
     TITLE = {Some conjectures concerning partial sums
              of generalized hypergeometric series},
 BOOKTITLE = {$p$-Adic Functional Analysis
              (Nijmegen, 1996)},
    SERIES = {Lecture Notes in Pure and Appl. Math.},
    VOLUME = {192},
     PAGES = {223--236},
 PUBLISHER = {Dekker, New York},
      YEAR = {1997},
}

@article{Zudilin2009,
    AUTHOR = {Zudilin, Wadim},
     TITLE = {Ramanujan-type supercongruences},
   JOURNAL = {J. Number Theory},
    VOLUME = {129},
      YEAR = {2009},
    NUMBER = {8},
     PAGES = {1848--1857},
       DOI = {10.1016/j.jnt.2009.01.013},
}

@article{Mortenson2003,
    AUTHOR = {Mortenson, Eric},
     TITLE = {Supercongruences between truncated
              ${}_2{F}_1$ hypergeometric functions
              and their {Gaussian} analogs},
   JOURNAL = {Trans. Amer. Math. Soc.},
    VOLUME = {355},
      YEAR = {2003},
    NUMBER = {3},
     PAGES = {987--1007},
       DOI = {10.1090/S0002-9947-02-03172-0},
}

@incollection{RodriguezVillegas2003,
    AUTHOR = {Rodriguez-Villegas, Fernando},
     TITLE = {Hypergeometric families of {Calabi--Yau}
              manifolds},
 BOOKTITLE = {Calabi--Yau Varieties and Mirror Symmetry
              (Toronto, ON, 2001)},
    SERIES = {Fields Inst. Commun.},
    VOLUME = {38},
     PAGES = {223--231},
 PUBLISHER = {Amer. Math. Soc., Providence, RI},
      YEAR = {2003},
}

@article{BerndtBhargavaGarvan1995,
  author  = {Berndt, Bruce C. and
             Bhargava, S. and
             Garvan, Frank G.},
  title   = {Ramanujan's Theories of Elliptic Functions
             to Alternative Bases},
  journal = {Transactions of the American Mathematical Society},
  volume  = {347},
  number  = {11},
  pages   = {4163--4244},
  year    = {1995},
  doi     = {10.1090/S0002-9947-1995-1311903-0}
}

@article{Zudilin2018,
  author  = {Zudilin, Wadim},
  title   = {A Hypergeometric Version of the
             Modularity of Rigid {Calabi--Yau} Manifolds},
  journal = {SIGMA},
  volume  = {14},
  year    = {2018},
  pages   = {086},
  doi     = {10.3842/SIGMA.2018.086}
}

@article{LiLongTu2022,
  AUTHOR = {Li, Wen-Ching Winnie and
            Long, Ling and Tu, Fang-Ting},
  TITLE = {A {Whipple} {${}_7F_6$}
           Formula Revisited},
  JOURNAL = {La Matematica},
  VOLUME = {1},
  YEAR = {2022},
  NUMBER = {2},
  PAGES = {480--530},
  DOI = {10.1007/s44007-021-00015-6},
}

@article{BorweinBorweinGlasserWan2011,
  AUTHOR = {Borwein, David and
            Borwein, Jonathan M. and
            Glasser, M. Lawrence and
            Wan, James G.},
  TITLE = {Moments of {Ramanujan}'s
           generalized elliptic integrals
           and extensions of {Catalan}'s constant},
  JOURNAL = {J. Math. Anal. Appl.},
  VOLUME = {384},
  YEAR = {2011},
  NUMBER = {2},
  PAGES = {478--496},
  DOI = {10.1016/j.jmaa.2011.06.001},
}

@article{MR3451938,
  AUTHOR = {Long, Ling and Ramakrishna, Ravi},
  TITLE = {Some supercongruences occurring
           in truncated hypergeometric series},
  JOURNAL = {Adv. Math.},
  VOLUME = {290},
  YEAR = {2016},
  PAGES = {773--808},
  MRNUMBER = {3451938},
  DOI = {10.1016/j.aim.2015.11.043},
}

@article{MR534763,
  AUTHOR = {Gross, Benedict H. and Koblitz, Neal},
  TITLE = {Gauss sums and the {$p$}-adic
           {$\Gamma$}-function},
  JOURNAL = {Ann. of Math. (2)},
  VOLUME = {109},
  YEAR = {1979},
  NUMBER = {3},
  PAGES = {569--581},
  MRNUMBER = {534763},
  DOI = {10.2307/1971226},
}

@article{Morita1975,
  AUTHOR = {Morita, Yasuo},
  TITLE = {A {$p$}-adic analogue of the
           {$\Gamma$}-function},
  JOURNAL = {J. Fac. Sci. Univ. Tokyo
             Sect. IA Math.},
  VOLUME = {22},
  YEAR = {1975},
  NUMBER = {2},
  PAGES = {255--266},
  DOI = {10.15083/00039754},
}

@article{RogersWanZucker2015,
  AUTHOR = {Rogers, Mathew and Wan, James G.
            and Zucker, I. J.},
  TITLE = {Moments of elliptic integrals
           and critical {$L$}-values},
  JOURNAL = {Ramanujan J.},
  VOLUME = {37},
  YEAR = {2015},
  NUMBER = {1},
  PAGES = {113--130},
  DOI = {10.1007/s11139-014-9584-5},
}

@book {MR1688958,
    AUTHOR = {Andrews, George E. and Askey, Richard and Roy, Ranjan},
     TITLE = {Special functions},
    SERIES = {Encyclopedia of Mathematics and its Applications},
    VOLUME = {71},
 PUBLISHER = {Cambridge University Press, Cambridge},
      YEAR = {1999},
     PAGES = {xvi+664},
      ISBN = {0-521-62321-9; 0-521-78988-5},
   MRCLASS = {33-01 (33-02)},
  MRNUMBER = {1688958},
MRREVIEWER = {Bruce\ C.\ Berndt},
       DOI = {10.1017/CBO9781107325937},

}

@article {MR4330088,
    AUTHOR = {Long, Ling and Tu, Fang-Ting and Yui, Noriko and Zudilin,
              Wadim},
     TITLE = {Supercongruences for rigid hypergeometric {C}alabi-{Y}au
              threefolds},
   JOURNAL = {Adv. Math.},
  FJOURNAL = {Advances in Mathematics},
    VOLUME = {393},
      YEAR = {2021},
     PAGES = {Paper No. 108058, 49},
      ISSN = {0001-8708,1090-2082},
   MRCLASS = {11F33 (11T24 14G10 14J32 14J33 33C20)},
  MRNUMBER = {4330088},
MRREVIEWER = {Hidenori\ Katsurada},
       DOI = {10.1016/j.aim.2021.108058},

}

@book {MR1625181,
    AUTHOR = {Berndt, Bruce C. and Evans, Ronald J. and Williams, Kenneth
              S.},
     TITLE = {Gauss and {J}acobi sums},
    SERIES = {Canadian Mathematical Society Series of Monographs and
              Advanced Texts},
      NOTE = {A Wiley-Interscience Publication},
 PUBLISHER = {John Wiley \& Sons, Inc., New York},
      YEAR = {1998},
     PAGES = {xii+583},
      ISBN = {0-471-12807-4},
   MRCLASS = {11L05 (11A15 11L10 11T22 11T24)},
  MRNUMBER = {1625181},

}

@article {MR4480299,
    AUTHOR = {Cantarini, Marco},
     TITLE = {A note on {C}lebsch-{G}ordan integral, {F}ourier-{L}egendre
              expansions and closed form for hypergeometric series},
   JOURNAL = {Ramanujan J.},
  FJOURNAL = {Ramanujan Journal. An International Journal Devoted to the
              Areas of Mathematics Influenced by Ramanujan},
    VOLUME = {59},
      YEAR = {2022},
    NUMBER = {2},
     PAGES = {549--557},
      ISSN = {1382-4090,1572-9303},
   MRCLASS = {33C20 (33C75 33E05 42C10)},
  MRNUMBER = {4480299},
       DOI = {10.1007/s11139-021-00496-7},

}

@article {MR3266484,
    AUTHOR = {Zhou, Yajun},
     TITLE = {On some integrals over the product of three {L}egendre
              functions},
   JOURNAL = {Ramanujan J.},
  FJOURNAL = {Ramanujan Journal. An International Journal Devoted to the
              Areas of Mathematics Influenced by Ramanujan},
    VOLUME = {35},
      YEAR = {2014},
    NUMBER = {2},
     PAGES = {311--326},
      ISSN = {1382-4090,1572-9303},
   MRCLASS = {33C45 (33C75 33E05 34E13 44A15)},
  MRNUMBER = {3266484},
DOI = {10.1007/s11139-013-9504-0},

}

@article {MR2845511,
    AUTHOR = {Wan, James G.},
     TITLE = {Moments of products of elliptic integrals},
   JOURNAL = {Adv. in Appl. Math.},
  FJOURNAL = {Advances in Applied Mathematics},
    VOLUME = {48},
      YEAR = {2012},
    NUMBER = {1},
     PAGES = {121--141},
      ISSN = {0196-8858,1090-2074},
   MRCLASS = {33C75 (33C20 60G50)},
  MRNUMBER = {2845511},
MRREVIEWER = {Daniele\ Ritelli},
       DOI = {10.1016/j.aam.2011.04.007},

}

@article {MR3231318,
    AUTHOR = {Zhou, Yajun},
     TITLE = {Legendre functions, spherical rotations, and multiple elliptic
              integrals},
   JOURNAL = {Ramanujan J.},
  FJOURNAL = {Ramanujan Journal. An International Journal Devoted to the
              Areas of Mathematics Influenced by Ramanujan},
    VOLUME = {34},
      YEAR = {2014},
    NUMBER = {3},
     PAGES = {373--428},
      ISSN = {1382-4090,1572-9303},
   MRCLASS = {33C05 (33C55 33C75 33E05 44A15)},
  MRNUMBER = {3231318},
MRREVIEWER = {S.\ Bhargava},
       DOI = {10.1007/s11139-013-9502-2},

}

@book {MR698779,
    AUTHOR = {Erd\'elyi, Arthur and Magnus, Wilhelm and Oberhettinger, Fritz
              and Tricomi, Francesco G.},
     TITLE = {Higher transcendental functions. {V}ol. {I}},
      NOTE = {Based on notes left by Harry Bateman,
              With a preface by Mina Rees,
              With a foreword by E. C. Watson,
              Reprint of the 1953 original},
 PUBLISHER = {Robert E. Krieger Publishing Co., Inc., Melbourne, FL},
      YEAR = {1981},
     PAGES = {xiii+302},
      ISBN = {0-89874-069-X},
   MRCLASS = {33-02 (01A75)},
  MRNUMBER = {698779},
}

@article {MR3848417,
    AUTHOR = {Li, Wen-Ching Winnie and Long, Ling and Tu, Fang-Ting},
     TITLE = {Computing special {$L$}-values of certain modular forms with
              complex multiplication},
   JOURNAL = {SIGMA Symmetry Integrability Geom. Methods Appl.},
  FJOURNAL = {SIGMA. Symmetry, Integrability and Geometry. Methods and
              Applications},
    VOLUME = {14},
      YEAR = {2018},
     PAGES = {Paper No. 090, 32},
      ISSN = {1815-0659},
   MRCLASS = {11F11 (11F67 11M36 33C05)},
  MRNUMBER = {3848417},
MRREVIEWER = {Wenjun\ Ma},
       DOI = {10.3842/SIGMA.2018.090},

}
\section*{List of notation}
\phantomsection
\addcontentsline{toc}{section}{List of notation}

\begingroup
\small
\setlength{\tabcolsep}{4pt}
\renewcommand{\arraystretch}{1.10}

\noindent
\begin{tabular}{@{}p{0.27\textwidth}p{0.69\textwidth}@{}}
	\toprule
	\textbf{Notation} & \textbf{Meaning} \\
	\midrule
	
	\multicolumn{2}{@{}l}{
		\textbf{Elliptic moments and modular forms}} \\
	
	$(a)_k$ &
	Rising factorial, with $(a)_0=1$. \\
	
	$F(x)$ &
	${}_2F_1(1/3,2/3;1;x)$. \\
	
	$A(\tau),B(\tau),C(\tau)$ &
	Cubic theta functions. \\
	
	$J,K,I$ &
	Cubic mixed, quadratic, and quadratic mixed moments. \\
	
	$W,S$ &
	Weighted Legendre projection and its associated
	${}_5F_4(1)$ series. \\
	
	$P_n,c_{2k}$ &
	Legendre polynomial and Fourier--Legendre coefficient. \\
	
	$g,a_n(g),L(g,s)$ &
	$g(\tau)=\eta(3\tau)^8$, its Fourier coefficients,
	and its $L$-function. \\
	
	$E,a_p(E)$ &
	CM elliptic curve $y^2=x^3+1$ over $\mathbb Q$
	and its Frobenius trace. \\
	
	$\mathcal J,\omega,j_p$ &
	Cubic Jacobi sum, Teichm\"uller character, and
	$j_p=\Gamma_p(1/3)^2/\Gamma_p(2/3)$. \\
	
	\midrule
	\multicolumn{2}{@{}l}{
		\textbf{Truncations and terminating deformations}} \\
	
	$p,m,N$ &
	Prime $p\ge7$, $m=(p-1)/2$, and
	$p=6N+1$ or $6N+5$. \\
	
	$\mathbb Q_p,\mathbb Z_p,\mathbb F_p$ &
	$p$-adic field, ring of integers, and residue field. \\
	
	$v_p,v_G$ &
	Normalized $p$-adic valuation and Gauss valuation. \\
	
	$b_k,s_k,h_k,R_k$ &
	Rising-factorial quotient, ${}_5F_4$ and ${}_7F_6$
	summands, and their ratio $R_k=h_k/s_k$. \\
	
	$S_p,V_p$ &
	$\sum_{k=0}^{p-1}s_k$ and
	$\sum_{k=0}^{p-1}h_k$, respectively. \\
	
	$t,w_k(t)$ &
	Deformation parameter and deformed ${}_5F_4$ summand. \\
	
	$F_p(t),G_p(t)$ &
	Deformed ${}_5F_4$ and ${}_7F_6$ truncations. \\
	
	$\widehat w_k(t),\widehat F_p(t)$ &
	Auxiliary deformed summand and sum terminating at $k=m$. \\
	
	$H_r$ &
	Harmonic number $\sum_{j=1}^r1/j$, with $H_0=0$. \\
	
	$d_n,x_n,A_n$ &
	$d_n=3n+1$, $x_n=d_n^2$, and $A_n=F_p(d_n)$. \\
	
	\midrule
	\multicolumn{2}{@{}l}{
		\textbf{Denominator clearing and interpolation}} \\
	
	$X$ &
	Polynomial variable $t^2$. \\
	
	$D_p,L_p,U_p$ &
	Common denominator and its lower and upper blocks. \\
	
	$\mathcal P_p,\mathcal H_p$ &
	Normalized polynomials $pD_pF_p(\sqrt X)$
	and $p^2D_pG_p(\sqrt X)$. \\
	
	$B_p$ &
	Scalar $p(3/2)_m(5/6)_m/(7/6)_m^2$. \\
	
	$\overline{f}$ &
	Coefficientwise reduction modulo $p$ in Section~5. \\
	
	$i,c,\Delta_n$ &
	Central index, $d_i=cp$, and
	$\prod_{j\ne n}(x_n-x_j)$. \\
	
	$\mathcal Q$ &
	Set of nonzero quadratic residues in $\mathbb F_p$. \\
	
	\midrule
	\multicolumn{2}{@{}l}{
		\textbf{$p$-adic gamma evaluation at split primes}} \\
	
	$A_{2N},\delta$ &
	Central terminating value $F_p(p)=A_{2N}$
	and shift $\delta=p/3$. \\
	
	$\Gamma_p,\mathcal G_p(x)$ &
	Morita's $p$-adic gamma function and
	$\Gamma_p(x+\delta)\Gamma_p(x-\delta)/\Gamma_p(x)^2$. \\
	
	$C_p$ &
	Unshifted gamma quotient in Section~6.2,
	equal to $j_p^3$. \\
	
	\bottomrule
\end{tabular}

\endgroup

\end{document}